\documentclass[a4paper,preprint,12pt]{elsarticle}
\usepackage[english]{babel}
\usepackage[latin1]{inputenc} 
\usepackage{amssymb} 
\usepackage{amsmath}         
\usepackage{amsthm}              
\usepackage{pb-diagram}              
\usepackage{epstopdf}       
\usepackage{graphicx}             
 \usepackage{epsfig}          
\usepackage{color}         
\usepackage{fancyhdr}    
 \usepackage{natbib}       
\usepackage{rotating} 
\usepackage[T1]{fontenc}        
\usepackage{url}                
\usepackage{mathtools}                 

\usepackage{vmargin}            
\usepackage[title]{appendix} 

\usepackage{lineno}
\usepackage{setspace}                      
\biboptions{square} 
\usepackage[colorlinks=true,linkcolor= blue,urlcolor=blue,citecolor=blue]{hyperref} 
\usepackage[ruled,vlined]{algorithm2e} 

\newcommand{\hh}{h}

 \newcommand{\bo}[1]{\mathbf{#1}}  
\def\indic{\hbox{1\kern-.24em\hbox{I}}}      

\newcommand{\var}{\mathbb{V}}  
\newcommand{\esp}{\mathbb{E}}    
\newcommand{\trace}{\text{Tr}}

\newcommand{\M}{f}

\newcommand{\N}{\mathbb{N}}

\newcommand{\norme}[1]{\left|\left| #1 \right|\right|_{2}}

\newcommand{\normf}[1]{\left|\left| #1 \right|\right|_F}
\newcommand{\norms}[1]{\left|\left| #1 \right|\right|_S}

\newcommand{\vect}{\text{Vec}}    

\newcommand{\x}{x}
\newcommand{\X}{X}

\newcommand{\R}{\mathbb{R}}

{\bf}{\it} 
\newtheorem{defi}{Definition}{\bf}{\it}  

\newtheorem{theorem}{Theorem}{\bf}{\it}     
{\bf}{\it}          
\newtheorem{rem}{Remark}{\bf}{\it} 
\newtheorem{corollary}{Corollary}{\bf}{\it} 

\newtheorem{assump}{Assumption}{\bf}{\it}  

\catcode`\"=\active
\catcode`\"=\active
\def"{\og\ignorespaces}
\def"{{\fg}}

\makeatletter
\def\ps@pprintTitle{%
  \let\@oddhead\@empty
  \let\@evenhead\@empty
  \def\@oddfoot{\reset@font\hfil\thepage\hfil}
  \let\@evenfoot\@oddfoot
}
\makeatother

\begin{document}       
\begin{frontmatter}          
\title{Lower-point-based and dimension-free mean squared errors estimators of derivatives with parametric convergence rates} 
\author[a,b]{Matieyendou Lamboni\footnote{Corresponding author: matieyendou.lamboni[at]gmail.com or [at]univ-guyane.fr; Dec.  2, 2026}}              
\address[a]{University of Guyane, Department DFR-ST, 97346 Cayenne, French Guiana, France}
\address[b]{228-UMR Espace-Dev, University of Guyane, University of R\'eunion, IRD, University of Montpellier, France.}                                                    
                                                                                        
\begin{abstract}     
This study investigates stochastic computations of cross-partial derivatives using lower $L\geq 1$ queries of functions at randomized points with a particular focus on high-order derivatives. The proposed L-point-based surrogates of cross-partial derivatives and the corresponding estimators are constructed by leveraging the convolution of the function of interest and known kernels of derivative orders;  $\ell_p$-spherical distributions on $\R^d$ with $d>0$ and concentration inequalities. The key finding is that the proposed lower-point-based estimators of cross-partial derivatives and Hessian matrices achieve dimension-free mean squared errors (MSEs) and parametric convergence rates for any value of $L\geq 1$, helping for breaking down the curse of dimensionality for derivative orders, say $|u| \in \{1, \ldots, d\}$, that are not too close to the dimensionality $d$ ($|u| \ll d$). The derived upper-bounds of MSEs are sharper than the best known bounds recently proposed.      
     
\end{abstract}        
\end{frontmatter}                        
     
 
        
\section{Introduction}        
 Known higher-order derivatives play an important role in modeling, such as (i) second-order stochastic optimizations (\cite{fabian71,prashanth16,agarwal17,zhu20,zhu22}); (ii) Taylor' series-based surrogates of models (see \cite{chkifa13} and references therein), which require derivatives of every order to achieve theoretical  dimension-free rates of convergence; (iii) the SS-ANOVA for which available first-order derivative data allow for improving the optimal nonparametric rates of convergence and for reaching dimension-free and parametric rates of convergence for additive functions (\cite{dai25}), and (iv) the derivative-based ANOVA and surrogates of models, which require only all of the cross-partial derivatives to reach parametric and dimension-free mean squared errors (MSEs) (see \cite{lamboni22,lamboni25stats} and references therein). Note that derivative-based ANOVA models also reach dimension-free and parametric rates of convergence for additive functions when using gradients only. Here, the dimension-free property means that one can bound the MSE with a quantity that does not depend on the dimensionality. \\     
                    
Enjoying such interesting properties of emulators (or models with perfect data) without known, analytical derivatives or derivative data requires being able to compute  higher-order cross-partial derivatives using fewer model runs, even for higher-dimensional models that are time-demanding.  Expecting computing such derivatives using a number of model runs that is less than the dimensionality $d$ requires relying on stochastic methods (\cite{robbins51,fabian71,nemirovsky83,polyak90,spall00,erdogdu15,prashanth16,agarwal17,zhu20,zhu22}). Indeed, dimension-free MSEs and parametric convergence rates have been reached in the work \cite{lamboni26axioms} for the gradients' estimations, and in \cite{lamboni26stats} for the Hessian  matrices and the cross partial derivatives of order $|u| \in \{1, \ldots, d\}$, not too close to the dimensionality, that is $|u|\ll d$.   
In both recent papers \cite{lamboni26axioms,lamboni26stats}, it is worth mentioning that the achievement of dimension-free properties is obtained by (i) leveraging $\ell_p$-spherical distributions on $\R^d$ or equivalent distributions, and (ii) under a technical condition, which requires using $L=|u|+1$  evaluations of models to construct surrogates of cross-partial derivatives of order $|u|$, with $|u|$ being the cardinality of $u \subseteq \{1, \ldots, d\}$. While such a technical requirement is tractable for small orders (i.e., $|u|=1,2$), it becomes a severe inconvenience for computing moderate and higher-order cross-partial derivatives, especially for one-point stochastic optimization problems and online learning algorithms. \\   
 
The core contribution is as follows: known kernels of order $|u|-1$, say $K_{|u|} :\R \to \R$, are used to replace the technical condition $L = |u|+1$ of \cite{lamboni26axioms,lamboni26stats}, so that dimension-free MSE estimators of high-order cross-partial derivatives and Hessian matrices are obtained for any $L \geq 1$ (including $L = 1$), together with sharper MSE upper-bounds compared to those of \cite{lamboni26stats}. Precisely,  given a $\ell_p$-spherically distributed random vector $\bo{V}$, reals $\beta_\ell \in \R$ with $\ell=1, \ldots, L \leq |u|+1$ and $\hh \in\R_+$, 
\begin{itemize}        
\item a functional convolution of $\M$ and $K_{|u|}$ of the form  
\begin{equation} \label{eq:decon}   
\displaystyle   
\mathsf{F} \left(\bo{x} + \beta_\ell\hh\bo{V} \right) := \int_{\R} \M\left(\bo{x} + \beta_\ell s \hh\bo{V} \right) K_{|u|}(s) \, ds, \quad \ell=1, \ldots, L \leq |u|+1 \, ,   
\end{equation}      
is used to proposed new surrogates and estimators of cross-partial derivatives of order $|u| \in \{1, \ldots, d\}$ as well as the Hessian estimates with $1\leq L \leq 3$. For instance, $L=1$ with $\beta_1=1$ corresponds to one-point-based estimators of cross-partial derivatives of every order and Hessian estimates; 
\item  the derived MSE upper-bound is of the form $\mathcal{O}\left(N^{-1} d^{-2|u|/p} \right)$ for cross-partial derivative estimates, and $\mathcal{O}\left(N^{-1} d^{-4/p} \frac{d^2}{(d+4)^2} \right)$ for Hessian estimates when choosing $p$ such that $d\ll p$. Such upper-bounds are shopper than those obtained in \cite{lamboni26stats} (see Section \ref{sec:lamb25stats});                   
\item  when $L=|u|+1$ and $K_{|u|}(s)=\delta(1-s)$ with $\delta(1-s)$ being the Dirac kernel, Equation (\ref{eq:decon}) comes down to $\M \left(\bo{x} + \beta_\ell\hh\bo{V} \right)$, which is used in \cite{lamboni26stats}. Therefore, the proposed estimators coincide with those of \cite{lamboni26stats} while the upper-bounds are sharper under a new proof strategy;
\item a unified framework of transforms of $\M$, leading to dimension-free MSEs of derivatives estimators with parametric rates, is provided.     
\end{itemize}           
Dimension-free MSEs and parametric rates of convergence are obtained by taking the values of $p$ such that   $p = r_0 d$ with $r_0 \in ]0,\, 0.5]$ or $p \geq 5d$, and provided that $|u|< d$.\\ 
                   
The paper is organized as follows: Section \ref{sec:dfparder} deals with kernel-based surrogates of cross-partial derivatives and estimators of such surrogates by (i) properly choosing kernels of given orders and a set of $L$ constraints, (ii) using the $\ell_p$ spherical distributions or equivalent distributions. Section \ref{sec:conv} examines the convergence analysis of lower L-point-based estimators of cross-partial derivatives, under precise structural assumptions on deterministic functions. The derived MSEs are used for choosing the hyper-parameters  (e.g., values of $p$) that lead to dimension-free properties. Section \ref{sec:esthess} examines  dimension-free MSE estimators of Hessian matrices using at most three evaluations of functions. Section \ref{sec:extdf} proposes transformations that can lead to dimension-free properties in addition to convolution kernels. A simulation study is  provided in Section \ref{sec:simu}, and we conclude this work in Section \ref{sec:con}.         
                                         
\section*{General notation}         
For an integer $d \in \N\setminus\{0\}$, denote with $\bo{\X} := (X_1, \, \ldots,\, X_d )$ a random vector of $d$ independent and continuous variables with marginal cumulative distribution functions (CDFs) $F_j,\, j=1, \ldots, d$.\\
For a non-empty subset $u \subseteq \{1, \ldots, d \}$, let $|u|$ be its cardinality, and denote $(\sim u) := \{1, \ldots, d \}\setminus u$.  Also, $\bo{\X}_u := (\X_j, \, \forall\, j \in u)$ stands for a subset of input variables.
   
\begin{assump}[A1]               
The input variables $\bo{X}$ is a random vector of independent variables, supported on an open set $\Omega \subseteq \R^d$. 
\end{assump}  
   
 Consider a partial differentiable function $\M : \Omega \to \R$ and a subset  $v \subseteq \{1,\, \ldots,\, d\}$ with $|v|>0$. Denote with $\mathcal{D}^{|v|}  \M := \left(\prod_{k \in v} \frac{\partial }{\partial x_{k}} \right) \M$ the $|v|^{\text{th}}$ weak cross-partial derivatives of $\M$ w.r.t. each $\x_{k}$ for any $k \in v$. \\ 
Likewise, given $\Vec{\boldsymbol{\imath}} :=(i_1, \ldots, i_d)  \in \N^d$, denote    
$\mathcal{D}^{(\Vec{\boldsymbol{\imath}})}\M := \left(\prod_{k=1}^d  \frac{\partial^{i_k} }{\partial x_{k}} \right)\M$. Taking $\indic_{v}(j) =1$ if $j\in v$ and zero otherwise, and using $\Vec{\boldsymbol{v}} := \left(\indic_{v}(1), \ldots, \indic_{v}(d) \right)$ allow to write              
$       
\mathcal{D}^{|v|}  \M =  \mathcal{D}^{(\Vec{\boldsymbol{v}})}\M     
$. 
Moreover, denote $\bo{x}^{\Vec{\boldsymbol{\imath}}} := \prod_{k=1}^d x_k^{i_k}$, $\Vec{\boldsymbol{\imath}}! := i_1! \ldots i_d!$, and define the H\"older  space of $\alpha$-smooth functions as follows: $\forall \, \bo{x}, \bo{y} \in \R^d$    
$$        
\displaystyle            
\mathcal{H}_\alpha := \left\{
\M : \R^d \to \R \, : \,  
\left|\M(\bo{x}) - \sum_{0\leq i_1+\ldots+i_d \leq \alpha-1} 
\frac{\mathcal{D}^{(\Vec{\boldsymbol{\imath}})}\M(\bo{y})}{\Vec{\boldsymbol{\imath}}!} \left(\bo{x}-\bo{y} \right)^{\Vec{\boldsymbol{\imath}}} \right| 
  \leq M_\alpha \norme{\bo{x}- \bo{y}}^\alpha \right\} \, ,      
$$            
with $\alpha\geq 1$; $M_\alpha>0$ being the H\"older constant and $\norme{\cdot}$ being the Euclidean norm. \\    

Denote with  $||\cdot||_p$ the $\ell_p$-norm for any $p\geq 1$; $||\cdot||_s$ the spectral norm and $||\cdot||_F$ the Frobenius norm. The unit $\ell_p$-ball and $\ell_p$-sphere are respectively defined by
$$
\displaystyle  
\mathcal{B}_p := \left\{ \bo{x} \in \R^d \, : \, ||\bo{x}||_p  <1 \right\}; 
\qquad \quad 
\partial\mathcal{B}_p := \left\{ \bo{x} \in \R^d \, : \, ||\bo{x}||_p  = 1 \right\} \, .   
$$        
 
In what follows, $\esp[\cdot]$  and $\var[\cdot]$ stand for the expectation operator and the variance operator, respectively.

\section{Kernel-based stochastic surrogates of cross-partial derivatives and estimators} \label{sec:dfparder} 
This section aims at introducing the $L$-point-based surrogates of cross-partial derivatives of every order using small values of $L$ thanks to kernels of the corresponding derivative order. Precisely, kernel-based stochastic surrogates and estimators of $\mathcal{D}^{|u|}\M(\bo{x})$ for all $u \subseteq \{1, \ldots, d\}$ are presented. 
   
\subsection{Kernels of a given order}  
Consider a measurable function $K : \Omega_0 \subseteq \R \to \R$ and the integer $M \geq 1$. 
\begin{defi} (\cite{polyak90,tsybakov09}). The function $K$ is said to be a kernel of order $M$, whenever the map $s \mapsto s^m K(s)$ is integrable for any $m \in  \{0, \ldots, M+1 \}$ and  
$$ 
\displaystyle   
\int_{\Omega_0} K(s) \, ds =1\, ,
\quad
\int_{\Omega_0} s^m K(s) \, ds =0, \; \forall \, m =1, \ldots, M\, , 
\quad
\int_{\Omega_0} s^{M+1} K(s) \, ds \neq 0 \, .     
$$
\end{defi}   
 
An instance of a kernel of order $M$, constructed in \cite{tsybakov09} (Proposition 1.3), is given as follows: 
$$
\displaystyle  
K : [-1, 1] \to \R \, ,
\qquad \quad
K(s) = \sum_{k=0}^{M} \phi_k(0) \phi_k(s) \, ,   
$$
 where $\left\{ \phi_k(s) \right \}_{k=0}^\infty$ is the $L_2$-orthonormal basis of Legendre polynomials in $[-1, 1]$. Such a kernel is given as 
$$
\displaystyle  
\phi_0(s) = \sqrt{2}/2 \, , 
\qquad \quad   
\phi_k(s)= \frac{1}{2^k\, k!}  \sqrt{\frac{2k+1}{2}} \frac{d^k}{dx^k}( (x^2-1)^k), \, k\geq 1 \, . 
$$             
         
A kernel of order $M=|u|-1$ (noted $K_{|u|}$) can contribute to (i) isolate the $|u|$th-order derivatives, and (ii) to improve the order of approximations of derivatives. But, such kernels are not necessary for accomplishing (i). It is shown in \cite{lamboni24stats,lamboni25stats,lamboni26stats} that random vectors listed in Section \ref{sec:rand} are sufficient for isolating the target $|u|$th-order derivatives and  to obtain the appropriate surrogates of cross-partial derivatives. Here, a kernel of order $M=|u|-1$ is technically needed to achieve the dimension-free (Df) property of the proposed estimators of derivatives when $L=1$ at least. By definition of derivatives,  local perturbations should be considered, leading to work with any kernel of order $|u|-1$ defined on $\Omega_0 \subseteq [-1, \, 1]$. For the sake of simplicity, we will start with kernels defined on $\Omega_0=[-1, \, 1]$, and then extend such a procedure in Section \ref{sec:extdf} using other kernels and transformations.\\ 
  
By using $\Omega_0=[-1, \, 1]$, consider the uniformly-distributed random variable $S \sim \mathcal{U}(-1, 1)$, and define for any $m \in \N$,        
$$
\displaystyle   
\Upsilon_{m, |u|} := \esp_S \left[S^{m} K_{|u|}(S) \right] \, ,  
\qquad \quad 
\bar{\Upsilon}_{m, |u|} := \esp_S \left[ \left|S^{m} K_{|u|}(S) \right| \right]  \, ,      
$$ 
leading to $\Upsilon_{0, |u|} =1/2$, $\Upsilon_{m, |u|}=0$ for $1\leq m \leq |u|-1$ and  $\Upsilon_{|u|}= \frac{1}{2}\int_{\Omega_0} s^{|u|} K_{|u|}(s)\, ds$.        
          
\subsection{Symmetric random vectors: $\ell_p$ spherical distributions} \label{sec:rand}
Consider the wide class of random vectors $\bo{V} :=(V_1, \ldots, V_d)$ such that (\cite{lamboni26axioms,lamboni26stats}):    
\begin{equation}    \label{eq:proned}   
\displaystyle  
\esp\left[\prod_{k \in u} V_k^{2} \right]=\sigma^2_{|u|}; \quad   
\qquad          
 \esp\left[\prod_{k=1}^d V_k^{q_k}\right] =0, \; \,\mbox{if, at least, one $q_k \in \N$ is odd} \, .  
\end{equation} 
Interesting examples of $\bo{V}$s are (i) random vectors that are $p$-spherically distributed on $\R^d$ (i.e.,  $\bo{V} \sim \mathcal{S}_{p,d}$ \cite{gupta97,valle12}), (ii) new random vectors proposed in \cite{javid19,richter19}, and (iii) random vectors defined as   
$
 \bo{\tilde{V}} = R \bo{\tilde{U}}  
$
where $R$ is a non-negative random variable, $\bo{\tilde{U}}$ is uniformly distributed over the unit $p$-ball and $R$ is independent of $\bo{\tilde{U}}$ (\cite{barthe05,barthe10,javid19}). A $p$-spherically  distributed vector $\bo{V} \sim \mathcal{S}_{p,d}$ has a similar representation, say $\bo{V} = R \bo{U}$ with  
$\bo{U}$ being uniformly distributed on the unit $p$-ball and $R$ being independent of $\bo{U}$. We also have the following properties of  $\bo{V} = R \bo{U}$ (see \cite{valle12}, Corollary 2.7): 
\begin{equation} \label{eq:sigur}  
\displaystyle  
\sigma^2_{|u|} =\esp\left[\prod_{k \in u} V_k^2\right] = \esp\left[R^{2|u|}\right] \esp\left[\prod_{k \in u} U_k^2\right] =  \frac{\esp\left[R^{2|u|}\right] \Gamma\left( d/p\right)}{\Gamma\left( (d+ 2|u|)/p \right)}
\left[\frac{\Gamma\left( 3/p\right)}{\Gamma\left(1/p \right)} \right]^{|u|}  \, ,  \nonumber  
\end{equation}
and that equation implies (\cite{lamboni26stats})    
\begin{equation} \label{eq:sigureq} 
\displaystyle  
\esp\left[\frac{R^{2|u|+1}}{\sigma^2_{|u|}}  \right] =  \frac{\Gamma\left( (d+ 2|u|)/p \right)}{\Gamma\left( d/p\right)} \left[\frac{\Gamma\left(1/p\right)}{\Gamma\left(3/p \right)} \right]^{|u|}
 \frac{\esp \left[R^{2|u|+1} \right]}{\esp \left[R^{2|u|} \right]} \, .           
\end{equation}  
 One can also deduce  $
\esp\left[R^2\right] = \sigma^2_1 \frac{\Gamma(1/p) \Gamma(d/p+2/p)}{\Gamma(3/p) \Gamma(d/p)} 
$. \\   
    
By construction, the uniformly-distributed  random variable $S \sim \mathcal{U}(-1, 1)$ is independent of $\bo{V}$ or $\bo{\tilde{V}}$. Also, consider the uniform bandwidth, that is,  $\hh_j=\hh \in \R_+$ for any $j \in \{1, \ldots, d\}$;  a perturbation random vector given by $\beta_\ell \hh S \bo{V}$ with $\beta_\ell \in \R$, $\ell=1, \ldots, L$ and $L \in \N \setminus\{0\}$. Denote $\mathcal{L} \subseteq \N$ such that $0, |u| \in \mathcal{L}$ and the cardinality $\left|\mathcal{L} \right|=L$. Define the constants $C_{\ell}^{(|u|)}, \, \ell=1, \ldots, L$ as the unique solution of the following system of equations:  
\begin{equation}  \label{eq:const}      
\displaystyle   
 \sum_{\ell =1}^L  C_{\ell}^{(|u|)} \beta_\ell^{\tau} =  \frac{\delta_{|u|, \tau}}{\Upsilon_{|u|}}, \quad \tau \in \mathcal{L} \, ,      
\end{equation}    
 by properly choosing $\beta_\ell$s, where $\delta_{|u|, \tau}$ stands for the Kronecker symbol. The above system will lead to at least two model evaluations. Taking $L=1$ implies using $\mathcal{L} =\{|u|\}$, $\beta_1=1$ and $C_{1}^{(|u|)}=1/\Upsilon_{|u|}$.\\   
     
Since L-point-based surrogates and estimators of cross-partial derivatives require $L$ evaluations of functions, this paper enables the construction of surrogates of high-order cross-partial derivatives using small values of $L \in \{1, 2, \ldots, |u|+1\}$. A particular choice $L=1$ will give nice estimators of derivatives as well, but under a substantial modification. Theorem \ref{theo:approxful} gives a surrogate of  $\mathcal{D}^{|u|}\M$, evaluated at a sample point $\bo{x}$ of $\bo{\X}$. 
\begin{theorem} \label{theo:approxful}      
Let $K_{|u|}$ be a kernel of order $|u|-1$ on $(-1, 1)$ for any $u \subseteq \{1, \ldots, d\}$ with $|u|>0$. If $\M \in \mathcal{H}_{\alpha}$ with $\alpha \geq |u|+1$ and (A1) hold, then  the one-point-based surrogate of derivatives is given by  
\begin{equation}  \label{eq:approxderil1}             
\displaystyle     
 \mathcal{D}^{|u|}\M(\bo{x}) =  \, \esp \left[ \frac{ \left\{\M\left(\bo{x} + S \hh\bo{V} \right)K_{|u|}(S) - \esp\left[\M\left(\bo{x} + S \hh\bo{V} \right) K_{|u|}(S)\right]\right\} }{\sigma^2_{|u|} \hh^{|u|} \Upsilon_{|u|}} \prod_{k \in u}  V_k \right] +  \mathcal{O}\left( \hh^2 \right)  \, ;     
\end{equation}   
 and the L-point-based surrogate is        
\begin{equation}  \label{eq:approxderilg}    
\displaystyle  
\mathcal{D}^{|u|}\M(\bo{x}) = \frac{1}{\hh^{|u|} \sigma_{|u|}^2} \sum_{\ell=1}^L C_{\ell}^{(|u|)} \esp \left[\M\left(\bo{x} + \beta_\ell S \hh\bo{V} \right) K_{|u|}(S) \prod_{k \in u} V_k \right] + \mathcal{O}(\hh^2) \, . 
\end{equation}               
\end{theorem}                 
\begin{proof}      
See Appendix \ref{app:theo:approxful} for the detailed proof.  
\end{proof}     
    
Different two-point based surrogates of $\mathcal{D}^{|u|}\M(\bo{x})$ can be derived, depending on the choice of $\beta_\ell$s. For instance, taking $\beta_1=1$ and $\beta_2=0$ requires using 
$C_{1}^{(|u|)} =- C_{2}^{(|u|)} = \frac{1}{\Upsilon_{|u|}}$, and one obtains
\begin{equation}  \label{eq:approxful2} 
\displaystyle  
\mathcal{D}^{|u|}\M(\bo{x}) = \frac{1}{\hh^{|u|} \sigma_{|u|}^2 \Upsilon_{|u|}} \esp \left[ \left\{\M\left(\bo{x} + S \hh\bo{V} \right) - \M\left(\bo{x}\right)\right\} K_{|u|}(S) \prod_{k \in u} V_k \right] + \mathcal{O}(\hh^2) \, .     
\end{equation} 

Another two-point-based surrogate of $\mathcal{D}^{|u|}\M(\bo{x})$ for only odd values of $|u|$ is  given by           
\begin{equation}       
\displaystyle     
 \mathcal{D}^{|u|}\M(\bo{x}) =   \frac{1}{2 \hh^{|u|} \sigma_{|u|}^2 \Upsilon_{|u|}}  \esp \left[ \left\{\M\left(\bo{x} + S \hh\bo{V} \right)- \M\left(\bo{x} - S \hh\bo{V} \right) \right\} K_{|u|}(S) \prod_{k \in u}  V_k \right] +  \mathcal{O}\left( \hh^2 \right)  \, .    \nonumber       
\end{equation}        
For even values of $|u|$, one may use $C_{1}^{(|u|)} = 1/ 2 \Upsilon_{|u|}$ and 
$C_{2}^{(|u|)} = \frac{1}{2 \Upsilon_{|u|} (-1)^{|u|}}$.  But, such a choice is not interesting, regarding the  dimension-free property, as $C_{1}^{(|u|)}  + C_{2}^{(|u|)}  \neq 0$ (see (\ref{eq:const})). An interesting option consists in taking $\beta_1= 1$, $\beta_2= -1/2$ and the corresponding $C_{\ell}^{(|u|)}$s thanks to Equation (\ref{eq:const}).  
It is worth noting that one can compute all the cross-partial derivatives of any order using the same $L$ evaluations of functions by (i) taking the kernel of the associated derivative order, and (ii) changing sometimes $C_{\ell}^{(|u|)}$s.   
              
\section{Convergence analysis of estimators of cross-partial derivatives} \label{sec:conv}     
Deriving the MSE requires precise structural assumptions on the  deterministic functions $\M$. This section deals with the fundamental convergence properties and the dimensional dependence arising solely from the estimation scheme, under the minimal smoothness assumption on $\M$, sufficient for the derivative's existence. 
      
\begin{assump}[A2]   
The function $\M \in \mathcal{H}_{\alpha_0}$ with $\alpha_0 := |u|+1$.    
\end{assump} 

Assumption (A2) does not depend on the dimensionality $d$ in general, except when $|u|$ is too close to $d$. Such a dimensional dependence also vanishes for highly smooth functions. We are going to rely on the spirit of the paper \cite{lamboni26stats} to derive the MSEs of the proposed estimators of cross-partial derivatives.  Define 
\begin{equation} \label{eq:funeq}  
\displaystyle   
\mathsf{F} \left(\bo{x} + \beta_\ell \hh\bo{V} \right) := \esp_S\left[\M\left(\bo{x} + \beta_\ell S \hh\bo{V} \right) K_{|u|}(S) \right] \, ,  \nonumber 
\end{equation}
and note that the surrogate of derivatives given by (\ref{eq:approxderilg}) becomes 
\begin{equation}  \label{eq:suroeq}   
\displaystyle    
\mathcal{D}^{|u|}\M(\bo{x})  \approx  \frac{1}{\hh^{|u|} \sigma_{|u|}^2} \sum_{\ell=1}^L C_{\ell}^{(|u|)} \esp\left[\mathsf{F}\left(\bo{x} + \beta_\ell \hh\bo{V} \right) \prod_{k \in u} V_k \right] \, , 
\end{equation}  
by independence between $\bo{V}$ and $S$.  It is worth noting that the surrogate of the form  (\ref{eq:suroeq}) has been treated in \cite{lamboni26stats}. Let us recall the following Taylor-type expansion of $\mathsf{F} \left(\bo{x} + \beta_\ell \hh\bo{V} \right)$ (see Appendix \ref{app:theo:approxful}): $\forall\, \alpha \geq |u|+1$,   
\begin{equation}  \label{eq:exptaleq} 
\displaystyle     
\mathsf{F} \left(\bo{x} + \beta_\ell \hh\bo{V} \right) 
= \M\left(\bo{x} \right)/2 +   \sum_{p \geq |u|}^{\alpha}  \sum_{||\Vec{\boldsymbol{\imath}}||_1= p}  \frac{\mathcal{D}^{(\Vec{\boldsymbol{\imath}})}\M(\bo{x}) }{\Vec{\boldsymbol{\imath}}!} (\beta_\ell \hh)^p  \bo{V}^{\Vec{\boldsymbol{\imath}}} \, \Upsilon_{p, |u|} \, ,      
\end{equation}         
and remark the presence of the unusual term $\Upsilon_{p, |u|}$. 
  
\subsection{Bias analysis of the L-point-based estimator} \label{sec:concbiasks}   
Consider two independent samples, that is, $\left\{\bo{V}_i=\left(V_{i,1}, \ldots, V_{i,d} \right) \right\}_{i=1}^N$ from $\bo{V}$ and $\left\{S_i \right\}_{i=1}^N$ from $S$. The L-point-based estimator of $\mathcal{D}^{|u|}\M(\bo{x})$ is given by  
\begin{equation}  \label{eq:surest0}   
\displaystyle    
\widehat{\mathcal{D}^{|u|}_N\M}(\bo{x}) :=  \frac{1}{N\,\hh^{|u|} \sigma_{|u|}^2} \sum_{i=1}^N \sum_{\ell=1}^L C_{\ell}^{(|u|)} \mathsf{F}\left(\bo{x} + \beta_\ell \hh \bo{V}_i \right) \prod_{k \in u} V_{i,k} \, , 
\end{equation} 
using the method of moments when the convolution model $\mathsf{F}$ can be directly evaluated. In the case of the kernel-based transform without $\mathsf{F}$,  the above estimator becomes 
\begin{equation}  \label{eq:surest}   
\displaystyle    
\widehat{\mathcal{D}^{|u|}_N\M}(\bo{x}) :=  \frac{1}{N\,\hh^{|u|} \sigma_{|u|}^2} \sum_{i=1}^N \sum_{\ell=1}^L C_{\ell}^{(|u|)} \M\left(\bo{x} + \beta_\ell \hh S_i \bo{V}_i \right) K_{|u|}(S_i) \prod_{k \in u} V_{i,k} \, ,  
\end{equation}    
by independence between $\bo{V}$ and $S$.\\   
To provide the bias of the proposed estimator of cross-partial derivatives in Corollary \ref{coro:parderordks}, define: $\forall\, m \in \N$,    
$$
\displaystyle  
\digamma_{m} := \sum_{\ell=1}^{L} \left| C_\ell^{(|u|)} \beta_\ell^{m} \right|;
 \qquad  \qquad    
\Bar{\digamma}_{m, |u|}  :=  \left| \Upsilon_{m, |u|} \right| \digamma_{m}; 
$$  
$$  
\displaystyle  
K_{1,p,d, |u|} := \left\{ \frac{\Gamma((4|u| +1)/p) \Gamma(d/p)}{\Gamma(1/p) \Gamma(d/p+ 4|u|/p) }  \right\}^{1/2}
\frac{\Gamma\left( (d+ 2|u|)/p \right)}{\Gamma\left( d/p\right)} \left[\frac{\Gamma\left(1/p\right)}{\Gamma\left(3/p \right)} \right]^{|u|} \, .       
$$ 
   
\begin{corollary} \label{coro:parderordks}      
Consider $\bo{V} \sim \mathcal{S}_{d, p}$ and (\ref{eq:const}). Assume that (A1)-(A2) hold. Then, there are $M_{|u|+1}>0$ and $C_p >0$ such that    
\begin{equation}  \label{eq:bias}                          
\displaystyle                 
  \left| 
\mathcal{D}^{|u|}\M(\bo{x}) - \esp \left[\widehat{\mathcal{D}^{|u|}_N\M}(\bo{x}) \right]
 \right| \leq \hh \sqrt{d}  M_{|u|+1}  \bar{\digamma}_{|u|+1, |u|} C_{p} K_{1,p,d, |u|} \frac{\esp \left[R^{2|u|+1} \right]}{\esp \left[R^{2|u|} \right]} \, .        
\end{equation}         
\end{corollary}             
\begin{proof}         
It is an application of Theorem 1 from \cite{lamboni26stats} associated with  $\mathsf{F} \left(\bo{x} + \beta_\ell \hh\bo{V} \right)$. The result follows directly by taking into account the extra term $\Upsilon_{|u|+1, |u|}$ (see $\bar{\digamma}_{|u|+1, |u|}$), which appears in the expansion of  $\mathsf{F} \left(\bo{x} + \beta_\ell \hh\bo{V} \right)$ given by (\ref{eq:exptaleq}). 
\end{proof} 

In view of Corollary \ref{coro:parderordks}, obtaining the dimension-free upper-bound of the bias requires relying on the following set of non-negative random variables:
$$
\displaystyle  
\mathcal{R}_1 := \left\{ R >0 : \esp[R^2] = \sigma^2_1 \frac{\Gamma(1/p) \Gamma(d/p+2/p)}{\Gamma(3/p) \Gamma(d/p)}; \; \exists\, B_1> 0,  \; \frac{\esp \left[R^{2|u|+1} \right]}{\esp \left[R^{2|u|} \right]} \leq B_1 \sqrt{\sigma_1^2} \right\} \, .  
$$
The set $\mathcal{R}_1$ is not empty.  Indeed, it contains the Dirac probability measure given by $R\sim \delta_{\eta}$, which requires taking  (see Equation (\ref{eq:sigureq}))    
$$
\displaystyle   
\eta^2 =\esp[R^2] = \sigma^2_1 \frac{\Gamma(1/p) \Gamma(d/p+2/p)}{\Gamma(3/p) \Gamma(d/p)} \, , 
$$       
leading to 
$$
\displaystyle   
  \frac{\esp \left[R^{2|u|+1} \right]}{\esp \left[R^{2|u|} \right]} = \eta; \qquad  B_1 = B_{1,*} := \sqrt{\frac{\Gamma(1/p) \Gamma(d/p+2/p)}{\Gamma(3/p) \Gamma(d/p)}} \, .    
$$   

One can also check that $\mathcal{R}_1$ contains also the random variable $R_0 \sim \mathcal{U}(0,\, \xi)$. Obviously, $\mathcal{R}_1$ contains other random variables, and the optimal choice will be discussed latter. Based on $\mathcal{R}_1$, the dimension-free upper-bound of the bias is derived below.  
        
\begin{corollary} \label{coro:parderordksdfb}      
Under the conditions of Corollary \ref{coro:parderordks}, if $\sigma_1^2 =\left(\sqrt{d} \bar{\digamma}_{|u|+1, |u|}  K_{1,p,d, |u|} B_1 \right)^{-2}$ and $R \in \mathcal{R}_1$, then 
$$ 
\displaystyle                   
 \left| 
\mathcal{D}^{|u|}\M(\bo{x}) - \esp \left[\widehat{\mathcal{D}^{|u|}_N\M}(\bo{x}) \right]
 \right| \leq \hh  M_{|u|+1}  C_{p}  \, . 
$$
\end{corollary}            
\begin{proof}        
It is straightforward using the upper-bound from Corollary \ref{coro:parderordks}. 
\end{proof}   
  
Corollary \ref{coro:parderordksdfb} then gives the dimension-free upper-bound of the bias, as the H\"older constant $M_{|u|+1} $ and $C_p$ from the concentration inequality do not depend on the dimensionality. 
 
\begin{rem} \label{rem:sig} 
The value $\sigma_{op}^{2} := \left(\sqrt{d} \bar{\digamma}_{|u|+1, |u|}  K_{1,p,d, |u|} B_1 \right)^{-2}$ should be used as a good practical proxy of $\sigma_1^2$, as $M_{|u|+1} $ and $C_p$ are not known in general. A good theoretical choice of $\sigma_1^2$ is $\left(\sqrt{d} \bar{\digamma}_{|u|+1, |u|}  K_{1,p,d, |u|} B_1 M_{|u|+1} C_p  \right)^{-2}$.
\end{rem} 
\begin{rem} \label{rem:ll1}
When $L=1$, one should use the following estimator so as to reach dimension-free properties:
\begin{equation}  \label{eq:surestl1}   
\displaystyle    
\widehat{\mathcal{D}^{|u|}_N\M}(\bo{x}) :=  \frac{1}{N\,\hh^{|u|} \sigma_{|u|}^2 \Upsilon_{|u|}} \sum_{i=1}^N \left[ \M\left(\bo{x} +  \hh S_i \bo{V}_i \right) K_{|u|}(S_i)  - \overline{\M_K\left(\bo{x} +  \hh S \bo{V} \right)}\right] \prod_{k \in u} V_{i,k} \, ,  
\nonumber 
\end{equation} 
where $\overline{\M_K\left(\bo{x} +  \hh S \bo{V} \right)} := \frac{1}{N} \sum_{i=1}^N \M\left(\bo{x} +  \hh S_i \bo{V}_i \right) K_{|u|}(S_i) $.  
\end{rem}    
\begin{rem}
The upper-bounds of the bias derived in Corollaries \ref{coro:parderordks}-\ref{coro:parderordksdfb} are valid using either estimator given by (\ref{eq:surest0}) or (\ref{eq:surest}).   
\end{rem}  
          
\subsection{Mean squared errors} \label{sec:convmseks}   
The MSEs are relevant for formally characterizing dimension-free property of estimators as well as for determining the optimal values of the hyper-parameters, such as the bandwidth  $\hh$ and the random variable $R$. Theorem \ref{theo:mseall} and Corollary \ref{coro:mseallop} deal with such issues under the minimal requirement on $\M$, and by considering only the L-point-based estimator of $\mathcal{D}^{|u|}\M(\bo{x})$ given by (\ref{eq:surest0}). To provide the MSE, define    
$$ 
\displaystyle   
K_{3,p, |u|} := \sqrt{\frac{4|u| C  \Gamma(4|u|/p)}{p c_0^{4|u|/p}}}   \left\{ \frac{\Gamma((4|u| +1)/p)}{\Gamma(1/p)} \right\}^{1/2}
 \left[\frac{\Gamma\left( 1/p\right)}{\Gamma\left(3/p \right)} \right]^{2|u|}  \, ,  
$$ 
with $C, c_0$ being constants from the concentration inequality that depend only on $p$. 
      
\begin{theorem} \label{theo:mseall}   
Under the conditions of Corollary \ref{coro:parderordksdfb}, assume that $\esp\left[R^{4|u|} \right] < +\infty$. Then, 
\begin{eqnarray}  \label{eq:mseall}                          
\displaystyle                 
 \esp\left[ \left( \widehat{\mathcal{D}^{|u|}_N\M}(\bo{x}) - \mathcal{D}^{|u|}\M(\bo{x})\right)^2 \right] 
& \leq &   \hh^2  M_{|u|+1}^2  C_{p}^2  + \frac{M_{|u|}^2 \digamma_{|u|}^2 \bar{\Upsilon}_{|u|}^2}{N d^{^{2|u|/p}}} \\      
& &  \times \frac{K_{3,p, |u|} \, \Gamma^2\left( (d+ 2|u|)/p \right)}{\Gamma^{1/2}(d/p+ 4|u|/p) \Gamma^{3/2}\left( d/p\right)}       
\frac{\esp\left[R^{4|u|} \right]}{\esp^2\left[R^{2|u|}\right]}  \, .    \nonumber      
\end{eqnarray}                 
\end{theorem}         
\begin{proof}        
 See Appendix \ref{app:theo:mseall} for the detailed proof.       
\end{proof} 
      
The last term of (\ref{eq:mseall}) represents the upper-bound of the variance of $\widehat{\mathcal{D}^{|u|}_N\M}(\bo{x})$, and it does not depend on neither the bandwidth $\hh$ nor $\sigma_1^2$ when $R=R_1 \sim \delta_\eta$ because  $\frac{\esp\left[R_1^{4|u|} \right]}{\esp^2\left[R_1^{2|u|}\right]} =1$. Concerning the optimal choice of $R$, consider a constant $B_2>0$ which is bounded away from zero and infinity, and define  
$$  
\displaystyle     
\mathcal{R}_2 :=\left\{ R \in \mathcal{R}_1 : \exists\, B_2 >0 ; \;  \frac{\esp\left[R^{4|u|} \right]}{\esp^2\left[R^{2|u|}\right]} \leq B_2 \leq 1  \right\} \, . 
$$  
Remark that $R_1 \in \mathcal{R}_2$, and define the optimal random variable as follows:
$$    
\displaystyle     
R_{*,|u|} := \arg\min_{R \in \mathcal{R}_2}  \frac{\esp\left[R^{4|u|} \right]}{\esp^2\left[R^{2|u|}\right]} \, .     
$$  
 Thus, the optimal MSE and parametric rate of convergence of the proposed estimator are derived in Corollary \ref{coro:mseallop} by considering   
$$
\displaystyle    
K_{4,p,d, |u|} := \frac{1}{d^{^{2|u|/p}}}  \frac{\Gamma^2\left( (d+ 2|u|)/p \right)}{\Gamma^{1/2}(d/p+ 4|u|/p) \Gamma^{3/2}\left( d/p\right)} 
\lessapprox 
\left\{ \begin{array}{cc}
1  & \mbox{if} \; p \ll d \\
\frac{\sqrt{5} d^{-2|u|/p}  d^2}{(d+2)^2}    &    d  \ll p \\
\end{array}  
\right.  \, ,      
$$   
where the approximation in $\lessapprox$ is a consequence of Lemma 1 provided in \cite{lamboni26axioms}, that is, 
\begin{equation}  \label{eq:appgam}
\displaystyle    
\frac{\Gamma((d+s)/p)}{\Gamma(d/p)}    
\approx  
\left\{ \begin{array}{cc} 
  d^{s/p} p^{-s/p} & \mbox{if} \, p\ll d \\
	\frac{d}{d+ s} \leq 1  & \mbox{if}\,  d \ll p\\         
	\end{array}      
\right.   \, .  
\end{equation} 
As a matter of fact, such approximations hold only for higher-values of $d$ or $p$. Precisely, the first approximation of $K_{4,p,d, |u|}$ holds when $p/d$ is close to zero according to Taylor's expansion (see Proof of Lemma 1 in \cite{lamboni26axioms}), leading to set $p=r_0 d$ with $r_0 \in]0, \, 0.5]$ for instance. The second one corresponding to $d  \ll p$ relies on $\Gamma(1/q) \approx q$ for any $q\geq 1$. This second approximation of $K_{4,p,d, |u|}$ holds for any $p \geq d+ 4|u| > d+ 2|u| > d$, leading to the following practical values of $p$: $p \geq 5d$.    
    
\begin{corollary} \label{coro:mseallop}    
Under the conditions of Theorem \ref{theo:mseall}, let $R = R_{*,|u|}$. Then, 
\begin{equation}   
\displaystyle           
 \esp\left[ \left( \widehat{\mathcal{D}^{|u|}_N\M}(\bo{x}) - \mathcal{D}^{|u|}\M(\bo{x})\right)^2 \right] 
 \leq  \hh^2  M_{|u|+1}^2 C_{p}^2  + \frac{M_{|u|}^2 \digamma_{|u|}^2 \bar{\Upsilon}_{|u|}^2}{N} K_{3,p, |u|} K_{4,p,d, |u|} \frac{\esp\left[R_{*,|u|}^{4|u|} \right]}{\esp^2\left[R_{*,|u|}^{2|u|}\right]}  \, ;    \nonumber         
\end{equation}         
Moreover, if $\hh =N^{-\gamma}$ with $\gamma \in]\frac{1}{2}, \, 1[$, then  
\begin{equation}                          
\displaystyle                   
 \esp\left[ \left( \widehat{\mathcal{D}^{|u|}_N\M}(\bo{x}) - \mathcal{D}^{|u|}\M(\bo{x})\right)^2 \right] 
 =  \mathcal{O}\left( N^{-1} K_{4,p,d, |u|} \right) \, ,   \nonumber        
\end{equation}        
provided that $|u|$ is not close to $d$, as $K_{3,p, |u|}$ is omitted.  
\end{corollary}   
\begin{proof} 
It is straightforward using the upper-bound from Theorem \ref{theo:mseall}. 
\end{proof}    

To emphasize on the dimensional dependence,  the above upper-bound is given as follows: if $p\ll d$, then 
\begin{equation}                          
\displaystyle                 
 \esp\left[ \left( \widehat{\mathcal{D}^{|u|}_N\M}(\bo{x}) - \mathcal{D}^{|u|}\M(\bo{x})\right)^2 \right] 
 =  \mathcal{O}\left( N^{-1}\right) \, ,    \nonumber      
\end{equation} 
while the condition $d \ll p < +\infty$ leads to write   
\begin{equation}                          
\displaystyle                 
 \esp\left[ \left( \widehat{\mathcal{D}^{|u|}_N\M}(\bo{x}) - \mathcal{D}^{|u|}\M(\bo{x})\right)^2 \right] 
 =  \mathcal{O}\left( N^{-1} d^{-2|u|/p} \right) \, .   \nonumber      
\end{equation}           
            
As a matter of fact, the dimension-free MSE and the parametric rate of convergence are reached for  higher-values of $p$ such that $d \ll p$. But, let us recall such results are only valid  when $|u|$ is not too close to $d$ due to the term $K_{3,p, |u|}$. Also, taking $p\ll d$ gives dimension-free MSE, but the corresponding upper-bound of the MSE is greater than that of the case where $d \ll p$, regarding the dimensionality involved. Consequently, the optimal upper-bound is obtained by taking the practical value of $p$, e.g.  $p^* = 5d$.    
           
\begin{rem} \label{rem:band}  
Since $\hh \to 0$ is required by definition of derivatives, and the choice $\hh =N^{-\gamma}$ with $\gamma \in ]\frac{1}{2}, 1[$ results from the common practice in  nonparametric estimations, the value
 $\hh_{op} := 1/N$ is recommended, provided that it is greater than the precision of the computer used. 
\end{rem}    

\begin{rem}   
The Df-MSEs and parametric rates derived in this section rely on the expression of $\mathsf{F}\left(\bo{x} + \beta_\ell \hh \bo{V}_i \right)$ (see Equation (\ref{eq:surest0})). Since such a quantity is not often known, it can be obtained by averaging over $S_i$s. In this case, one obtains a kind of asymptotic Df-MSEs. Nevertheless, the equality of estimators proposed in (\ref{eq:surest0}) and (\ref{eq:surest}) helps for reaching such nice properties at least for a high value of $N$.  
\end{rem}       
   
\subsection{Link with related works based on $L=|u|+1$ model evaluations} \label{sec:lamb25stats}
Dimension-free computations of $\mathcal{D}^{|u|}\M$ have been considered in \cite{lamboni26stats} by making use of $L=|u|+1$-point-based estimators, resulting from a set of constraints. Such a framework is equivalent to that of this paper when taking $K_{}(s)=\delta(1-s)$, $L=|u|+1$ and $\mathcal{L} =\{0, 1, \ldots, |u|\}$, keeping in mind Equation (\ref{eq:const}). Under this framework, it is shown  that (see \cite{lamboni26stats})      
\begin{equation}                                 
\displaystyle                 
 \esp\left[ \left( \widehat{\mathcal{D}^{|u|}_N\M}(\bo{x}) - \mathcal{D}^{|u|}\M(\bo{x})\right)^2 \right] 
 =  \mathcal{O}\left( N^{-1} d^{2(|u|-1)/p} \right) \, ,   \nonumber      
\end{equation} 
when $p\ll d$ in one hand, and    
\begin{equation}                          
\displaystyle                 
 \esp\left[ \left( \widehat{\mathcal{D}^{|u|}_N\M}(\bo{x}) - \mathcal{D}^{|u|}\M(\bo{x})\right)^2 \right] 
 =  \mathcal{O}\left( N^{-1} d^{-2/p} \right) \, ,  \nonumber      
\end{equation}  
under the condition $d \ll p < +\infty$ in the other hand.\\          

The derivation of the MSE in Appendix \ref{app:theo:mseall} of this paper remains valid under the framework used in \cite{lamboni26stats}, because Equation (\ref{eq:GV}) holds thanks to the above set of $L=|u|+1$ constraints. As a matter of fact, Theorem \ref{theo:mseall} and Corollary \ref{coro:mseallop}  improve  results obtained in \cite{lamboni26stats}. Also, this paper brings new insight into the derivation of such results by providing direct, simple and detailed proofs.   
        
\section{Lower-point-based Estimator of the Hessian matrix} \label{sec:esthess}
 Hessian estimates have been investigated in different papers (see, e.g.,  \cite{prashanth16,zhu22,lamboni26stats} and references therein). Among others, the work in \cite{lamboni26stats} provided Hessian estimators that reach Df-MSEs and parametric rates of convergence, by making use of three queries of functions. This section aims to derive one or two-point-based estimators of the Hessian matrix. \\

Formally, the three-point-based estimator of the Hessian matrix $H(x) \in \R^{d \times d}$ is given by (\cite{lamboni26stats})  
$$   
\displaystyle 
\widehat{H}_N(\bo{x}) := \frac{1}{N \hh^2} \sum_{i=1}^N  \sum_{\ell=1}^{L=3} C_{\ell}^{(2)} \M\left(\bo{x} + \beta_\ell \hh\bo{V}_i \right)   \mathcal{M}_i   \, ,   
$$ 
where the entries of the matrix $\mathcal{M}_i$ are   
$$
\displaystyle 
 (\mathcal{M}_i)_{k_1 k_2} := \left\{ \begin{array}{cc}
  2\sum_{r=1}^d \left(\mathcal{E}_1^{-1} \right) _{k_1 r} V_{i, r}^2 & \mbox{if} \; k_1 =k_2 \\
	V_{i,k_1} V_{i,k_2}/ \sigma_2^2  & \mbox{otherwise} \\ 
	\end{array}   
\right.  \, .         
$$ 
with 
$$
\displaystyle  
\mathcal{E}_1 =\frac{\Gamma^2(3/p) \Gamma(d/p) \esp \left[R^4 \right] \mathcal{A}_1}{\Gamma^2(1/p)\Gamma((d+4)/p)}\, , 
\quad 
(\mathcal{A}_1^{-1})_{k_1 k_2}  = \frac{1}{(\nu-1+d)(\nu-1)} \left\{ 
\begin{array}{cc}
\nu-2+d & \mbox{if} \, k_1=k_2 \\      
 -1   &  \mbox{otherwise}  \\    
\end{array} 
\right. \, ,   
$$
and $\nu := \frac{\Gamma(5/p) \Gamma(1/p)}{\Gamma^2(3/p)}$. According to the above sections, the kernel-based estimator of $H(x)$  becomes 
\begin{eqnarray}   
\displaystyle 
\widehat{H}_{N, L}(\bo{x}) &:=& \frac{1}{N \hh^2} \sum_{i=1}^N  \sum_{\ell=1}^{L \leq 3} C_{\ell}^{(2)} 
\mathsf{F}\left(\bo{x} + \beta_\ell \hh\bo{V}_i \right)  \mathcal{M}_i \nonumber \\
 &= &
\frac{1}{N \hh^2} \sum_{i=1}^N  \sum_{\ell=1}^{L \leq 3} C_{\ell}^{(2)} 
\M\left(\bo{x} + \beta_\ell S_i \hh\bo{V}_i \right) K_2(S_i)  \mathcal{M}_i
 \, ,          
\end{eqnarray} 
which is a particular case of the class of estimators given by Section \ref{sec:extdf}, that is,  
$$     
\displaystyle  
 \frac{1}{N \hh^2} \sum_{i=1}^N  \sum_{\ell=1}^{L \leq 3} C_{\ell}^{(2)} 
T(\M)\left(\bo{x} + \beta_\ell \hh\bo{V}_i \right)  \mathcal{M}_i \, .   
$$   
When $L=1$, the one-point-based estimator to be considered is    
\begin{equation} 
\displaystyle 
\widehat{H}_{N, 1}(\bo{x}) := \frac{ C_{1}^{(2)}}{N \hh^2} \sum_{i=1}^N   \left\{ 
\mathsf{F}\left(\bo{x} + \hh\bo{V}_i \right) - \esp \left[ \mathsf{F}\left(\bo{x} + \hh\bo{V}_i \right)\right] \right\}  \mathcal{M}_i   \, .        
\end{equation}   
It is to be noted that when $L=3$, there is no need to use a kernel. 
Properties of the proposed Hessian estimators are derived in the following theorem by considering  
$$ 
\displaystyle    
K_{5,d,p}  := \frac{\Gamma((d+4)/p)}{\Gamma^2(3/p)\Gamma\left( (d+5)/p \right)}\left[\Gamma\left(6/p\right) \Gamma\left(1/p\right)+ (d-1)\Gamma\left(5/p\right) \Gamma\left(2/p\right) \right] \, ;  
$$ 
$$
\displaystyle    
C_{2,p} := \sqrt{128 \norms{\mathcal{A}_1^{-1}}^4 \frac{\Gamma(4/p)}{p (c')^{4/p}} +  4 \tau_4 C_g}
\, , 
$$
$$
\displaystyle    
C_{2,p,d}' := \sqrt{32 \norms{\mathcal{A}_1^{-1}}^4 d^2 \frac{\Gamma(9/p) \Gamma(d/p)}{\Gamma(1/p) \Gamma((d+8)/p)} +  4 \tau_4 C_g} \, .      
$$ 
      
\begin{theorem} \label{theo:msehessall}
Under the conditions of Corollary \ref{coro:parderordks} with $|u|=2$, let  $\hh_j=\hh$ and $1\leq L \leq 3$. If (A1)-(A2) hold, then  
\begin{eqnarray}    
\displaystyle  
\esp\left[ \normf{H(\bo{x}) -   \widehat{H}_{N, L}(\bo{x})}^2 \right] & \leq & 
d \hh^2   M_{3}^2  \bar{\digamma}_{3, 2}^2 \frac{\esp^2 \left[R_{*,2}^{5} \right]}{\esp^2 \left[R_{*,2}^{4} \right]}
\left[(d^2-d) C_{p}^2 K_{1,p,d, 2}^2 + 4 K_{5,d,p}^2 ||\mathcal{A}_1^{-1} ||_s^2     
 \right]   \nonumber \\  
 & & + 
\frac{M_{2}^2 \bar{\Upsilon}_{2}^2  \digamma_{2}^2}{N d^{^{4/p}}}  \frac{\esp\left[R_{*,2}^8 \right]}{\esp^2 \left[R_{*,2}^4 \right]} \left[\frac{ \Gamma^2(1/p)\Gamma((d+4)/p)}{\Gamma^2(3/p) \Gamma(d/p)} \right]^2 \min \left(C_{2,p}, \, C_{2,p,d}' \right)  
\, .   \nonumber       
\end{eqnarray}    
\end{theorem}      
\begin{proof}  
See Appendix \ref{app:theo:msehessall}. 
\end{proof}    
Based on the upper-bound of the MSE provided in Theorem \ref{theo:msehessall}, the derivation of the parametric and dimension-free rate of convergence is straightforward (see Corollary \ref{coro:msehessall}). To that end, define
$$
\displaystyle  
\sigma_{1, H}^2 :=     \left( d  \bar{\digamma}_{3, 2}^2 
\left[(d^2-d) C_{p}^2 K_{1,p,d, 2}^2 + 4 K_{5,d,p}^2 ||\mathcal{A}_1^{-1} ||_s^2     
 \right] B_{1}^2 \right)^{-1} \, .      
$$      
  
\begin{corollary} \label{coro:msehessall}
Consider $\bo{V} \sim \mathcal{S}_{d, p}$ with $R \sim \delta_\eta$ with $\sigma_1^2= \sigma_{1, H}^2$; $\hh =N^{-\gamma}$ with $\gamma \in ]\frac{1}{2}, \, 1[$;  $1\leq L \leq 3$. Assume that (A1)-(A2) hold.
Then, \\

(i)  
$$   
\displaystyle 
\esp\left[ \normf{H(\bo{x}) -  \widehat{H}_N(\bo{x})}^2 \right]  =
\mathcal{O}\left( N^{-1}  d^{-4/p} \frac{\Gamma^2((d+4)/p)}{\Gamma^2(d/p)}  \right)  \nonumber \, .     
$$   

(ii) If $d \ll p$, then    
$$   
\displaystyle 
\esp\left[ \normf{H(\bo{x}) -  \widehat{H}_N(\bo{x})}^2 \right]  =
\mathcal{O}\left( N^{-1}   d^{-4/p} \frac{d^2}{(d+4)^2} \, \right)  \nonumber \, .   
$$     
  
 (iii) if $p \ll d$, then                  
$$   
\displaystyle 
\esp\left[ \normf{H(\bo{x}) -  \widehat{H}_N(\bo{x})}^2 \right]  =  
\mathcal{O}\left( N^{-1}  \min \left(d, d^{4/p}\right) \right)  \nonumber \, .     
$$   
\end{corollary}        
Point (i) is straightforward using  $C_{2,p}$ from Theorem \ref{theo:msehessall}. Point (ii)-Point (iii) result from Equation (\ref{eq:appgam}).  
It turns out that the dimension-free upper-bound of the MSE of $\widehat{H}_N(\bo{x})$ is reached by taking (i)  higher values of $p$, that is, $d \ll p$,  or (ii) values of  $p$ such that $6 \log(d) \leq p \ll d$. 
						      
\section{A unified framework for dimension-free MSEs of derivatives estimators with parametric rates} \label{sec:extdf}
In addition to kernels defined on $[-1, \, 1]$, one can also rely on kernels of order $M$ defined in \cite{goldenshluger11}, such as 
$$
\displaystyle  
K(s) = \sum_{k=1}^M \binom{M}{k} (-1)^{k+1} \frac{1}{k} w(s/k), \quad \mbox{with}\, \int_{\Omega_0} w(s) \, ds =1 \, . 
$$ 
One may use $w(s) := w_0 \left( \frac{\sin(s/(M+2))}{s/(M+2)} \right)^{M+2}$ or $w(s) =w_0 (s-0.5)^{M+1} (s +0.5)^{M+1} \indic_{[-0.5, 0.5]}(s)$, with $w_0$ ensuring $\int_{\Omega_0} w(s) \, ds =1$  (see \cite{comte13} for more details). \\          
Since different kernels can lead to transformations of the form $\mathsf{F} \left(\bo{x} + \beta_\ell \hh\bo{V} \right)$, satisfying Equations (\ref{eq:suroeq})-(\ref{eq:exptaleq}), let us include them in a wider class of transformations that can lead to dimension-free MSEs of the corresponding estimators of $\mathcal{D}^{|u|}\M$.    
    
\begin{defi} \label{def:transbdf}
A transform $T$ of $\M$ is said to be Df-MSE compatible for $\mathcal{D}^{|u|}\M$ estimates if there exists reals $\chi_0$, $\chi_{|u|, |u|} \neq 0$ and $\chi_{p, |u|}$ with $p\geq |u| +1$ such that the following Taylor expansion holds:   
$$ 
T(\M)\left(\bo{x} + \beta_\ell \hh\bo{V} \right) =  \chi_0 \M\left(\bo{x} \right) +   \sum_{p \geq |u|}^{\alpha}  \sum_{||\Vec{\boldsymbol{\imath}}||_1= p}  \frac{\mathcal{D}^{(\Vec{\boldsymbol{\imath}})}\M(\bo{x}) }{\Vec{\boldsymbol{\imath}}!} (\beta_\ell \hh)^p  \bo{V}^{\Vec{\boldsymbol{\imath}}} \, \chi_{p, |u|} \, . 
$$  
\end{defi} 
Remark that $\mathsf{F} \left(\bo{x} + \beta_\ell \hh\bo{V} \right)$ is a kernel-based transform of $\M$ that is dimension-free compatible for $\mathcal{D}^{|u|}\M$ estimates. Using Definition \ref{def:transbdf} and Theorem \ref{theo:approxful}, the derivation of general expressions of $\mathcal{D}^{|u|}\M$ and its   estimator is straightforward. Indeed, one has to set $\Upsilon_{p, |u|}=\chi_{p, |u|}$ in Equation (\ref{eq:const}), and to replace  $\mathsf{F} \left(\bo{x} + \beta_\ell \hh\bo{V} \right)$ in (\ref{eq:suroeq}) with  $T(\M)\left(\bo{x} + \beta_\ell \hh\bo{V} \right)$, that is, 
\begin{equation}   
\displaystyle    
\mathcal{D}^{|u|}\M(\bo{x})  \approx  \frac{1}{\hh^{|u|} \sigma_{|u|}^2} \sum_{\ell=1}^L C_{\ell}^{(|u|)} \esp\left[T(\M)\left(\bo{x} + \beta_\ell \hh\bo{V} \right) \prod_{k \in u} V_k \right] \, . \nonumber 
\end{equation} 
       
 Based on the proofs of Theorems \ref{theo:approxful}-\ref{theo:mseall} and Corollary \ref{coro:mseallop}, it is worth noting that Definition \ref{def:transbdf} combined with $\ell_p$-spherically distributed random vectors $\bo{V}$ is a sufficient condition to reach dimension-free MSEs of $\mathcal{D}^{|u|}\M$'s estimator.    
    
\section{Simulation study} \label{sec:simu}  
These simulations aim at illustrating the dimension-free properties and the parametric rates of convergence of the proposed estimators, by using the following functions:
$$
\displaystyle
 \M_1(\bo{x}) := \exp\left( \sum_{j=1}^d x_j\right) ; 
\qquad
\M_2(\bo{x}) := \norme{\bo{x}}^2 ;   
\qquad 
\M_3(\bo{x}) := \prod_{j=1}^d x_j \, .  
$$
Only,  $\mathcal{D}^{|u|}\M$s with $|u|=2$ are going to be illustrated with $L=1$ and $L=2$ when the kernel-based estimators are used. The estimator given by Remark \ref{rem:ll1} when $L=1$, and the estimator associated with $\beta_1=1,\, \beta_2=-0.95$ when $L=2$ are used in these simulations.
When $L=3$, only estimators without kernels are considered using $-1, 0, 1$ as the values of $\beta_\ell$s. 
The MSEs, which contain both the  biases and variances are used to assess the efficiency of the proposed estimators. Formally, the MSEs are computed as follows:                    
$$   
\displaystyle
MSE_H :=  \frac{1}{N_r} \sum_{\imath=1}^{N_r=30} \normf{\widehat{H}_{\imath}(\bo{x})- H(\bo{x})}^2 \, ,  
$$          
with $\widehat{H}_{\imath}(\bo{x})$ being the $\imath$th estimated values of the Hessian matrix.  \\
  
The values of $N$ such that $N > d+1$ are used in order to be able to generate quasi-perfect orthogonal samples of $\bo{V}$s and $S$s thanks to the  Gram-schmidt procedure. Note that such a numerical requirement contributes to speed up the convergence of estimates. The R-package LHS and the R-package greybox are used for generating the values of  $d$ independent $p$-generalized (standard) Gaussian variables (i.e., $\bo{G} :=(G_1, \ldots, G_d$)), which  are used to form $\bo{V}$s  as follows: $V_j =G_j/||\bo{G}||_p; \, j=1 \ldots, d$. Finally, to ensure perfect-orthogonal generated values of $V_j$s and $S$s,  the Gram-schmidt procedure is applied on initial values of $V_j$s and $S$s. \\  
Concerning the hyper-parameters, the values derived in this paper are used. Indeed, $p=0.25d, 5d$ are considered. The quantity $\sigma_{1}$ is practically approximated by
$$     
\displaystyle       
\sigma_{1,H} \approx  \left(d^{3/2} K_{1,p,d,|u|} B_1^* \right)^{-1}
 \, ,   
$$	  
by omitting unknown terms and $\bar{\digamma}_{|u|+1},|u|$.  The theoretical bandwidth $\hh=1/N$ appears to be not efficient for the MSEs, as it is derived using the upper-bounds of MSEs. Therefore, a practical  bandwidth $\hh^*_p= (1/N)^{1/128}$ is used according to our previous analysis (see figures in Appendix \ref{app:simuk}). The total cost in terms of model runs is $LN$. \\

\begin{figure}[!hbp]  
\begin{center}
\includegraphics[height=15cm,width=9cm,angle=270]{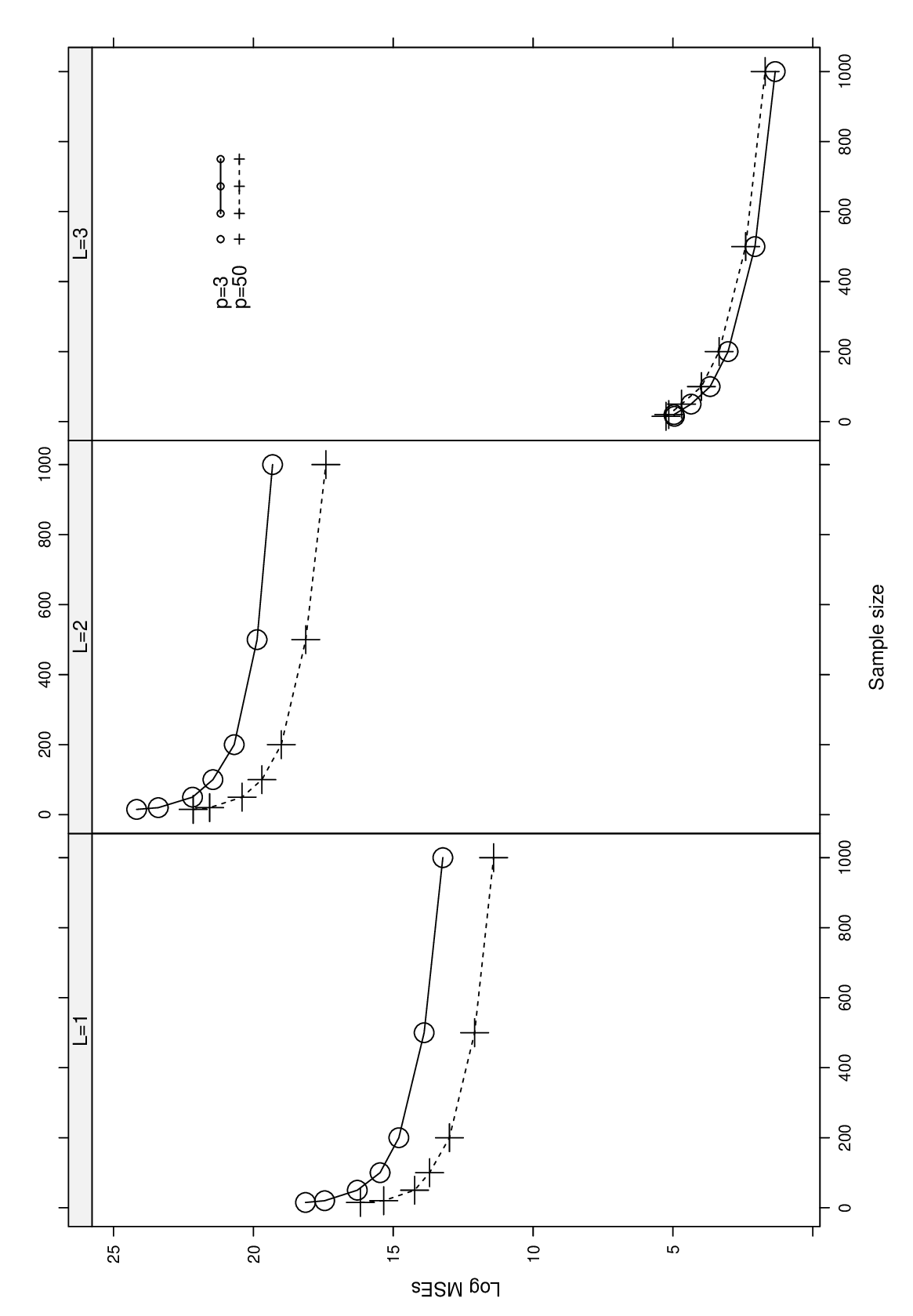}      
\end{center} 
\caption{Mean squared errors for the Hessian of $\M_1$ evaluated at $\bo{0}$ when $d=10$.}         
 \label{fig:expo10}           
\end{figure}

\begin{figure}[!hbp]  
\begin{center}
\includegraphics[height=15cm,width=9cm,angle=270]{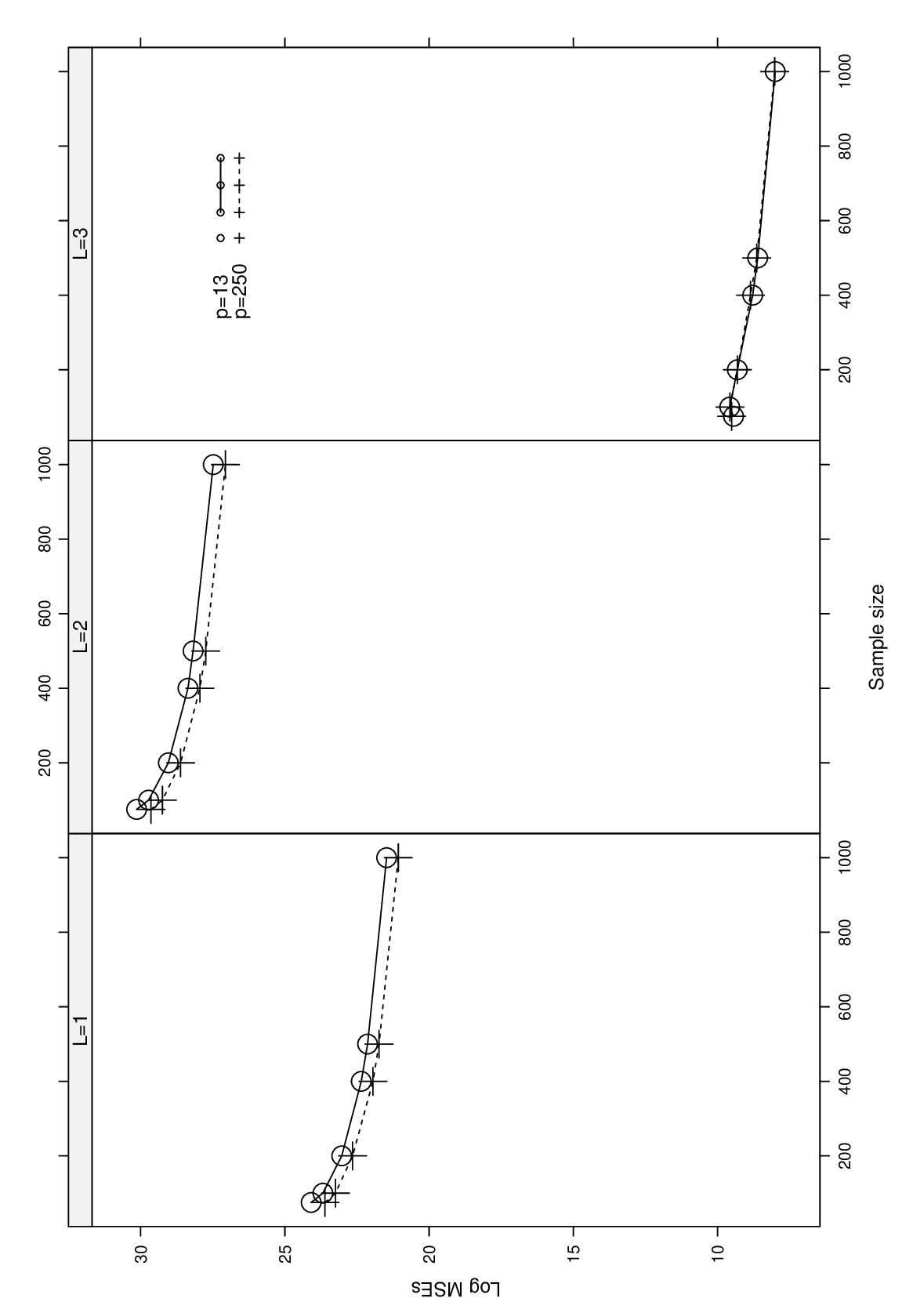}      
\end{center} 
\caption{Mean squared errors for the Hessian of $\M_1$ evaluated at $\bo{0}$ when $d=50$.}         
 \label{fig:expo50}           
\end{figure}

\begin{figure}[!hbp]  
\begin{center}
\includegraphics[height=15cm,width=9cm,angle=270]{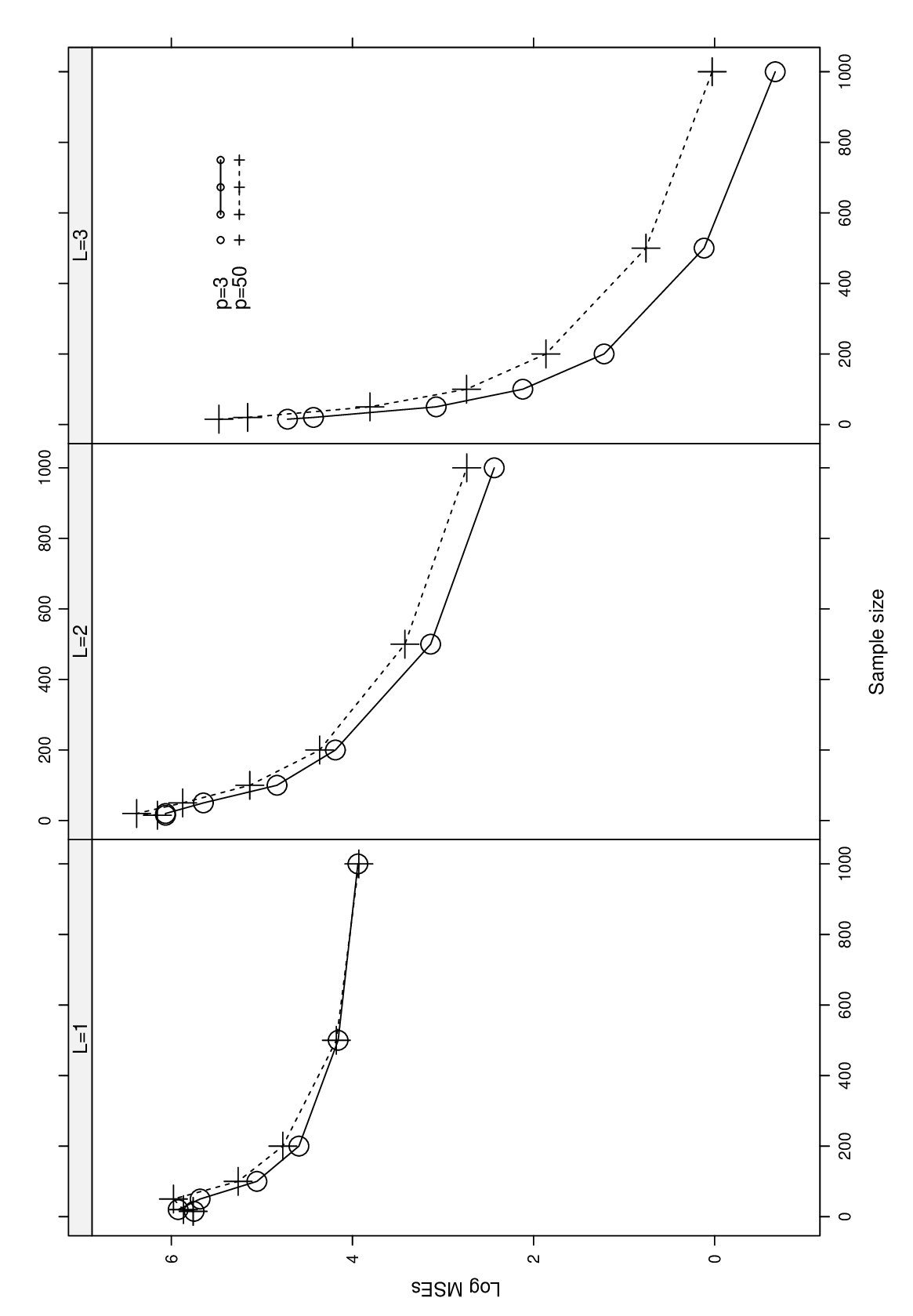}      
\end{center} 
\caption{Mean squared errors for the Hessian of $\M_2$ evaluated at $\bo{0}$ when $d=10$.}         
 \label{fig:norm10}           
\end{figure}

\begin{figure}[!hbp]  
\begin{center}
\includegraphics[height=15cm,width=9cm,angle=270]{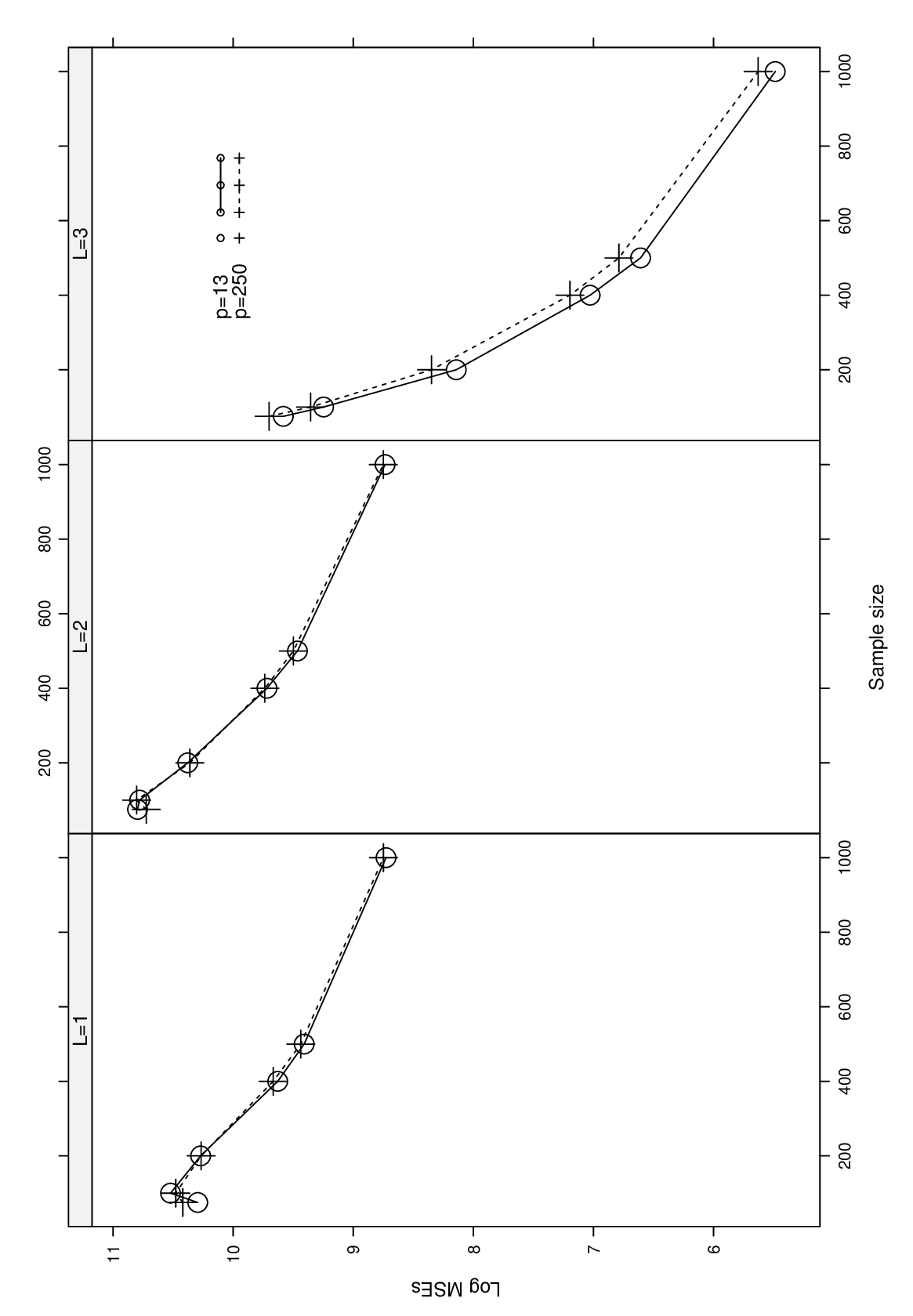}      
\end{center} 
\caption{Mean squared errors for the Hessian of $\M_2$ evaluated at $\bo{0}$ when $d=50$.}         
 \label{fig:norm50}           
\end{figure}

\begin{figure}[!hbp]  
\begin{center}
\includegraphics[height=15cm,width=9cm,angle=270]{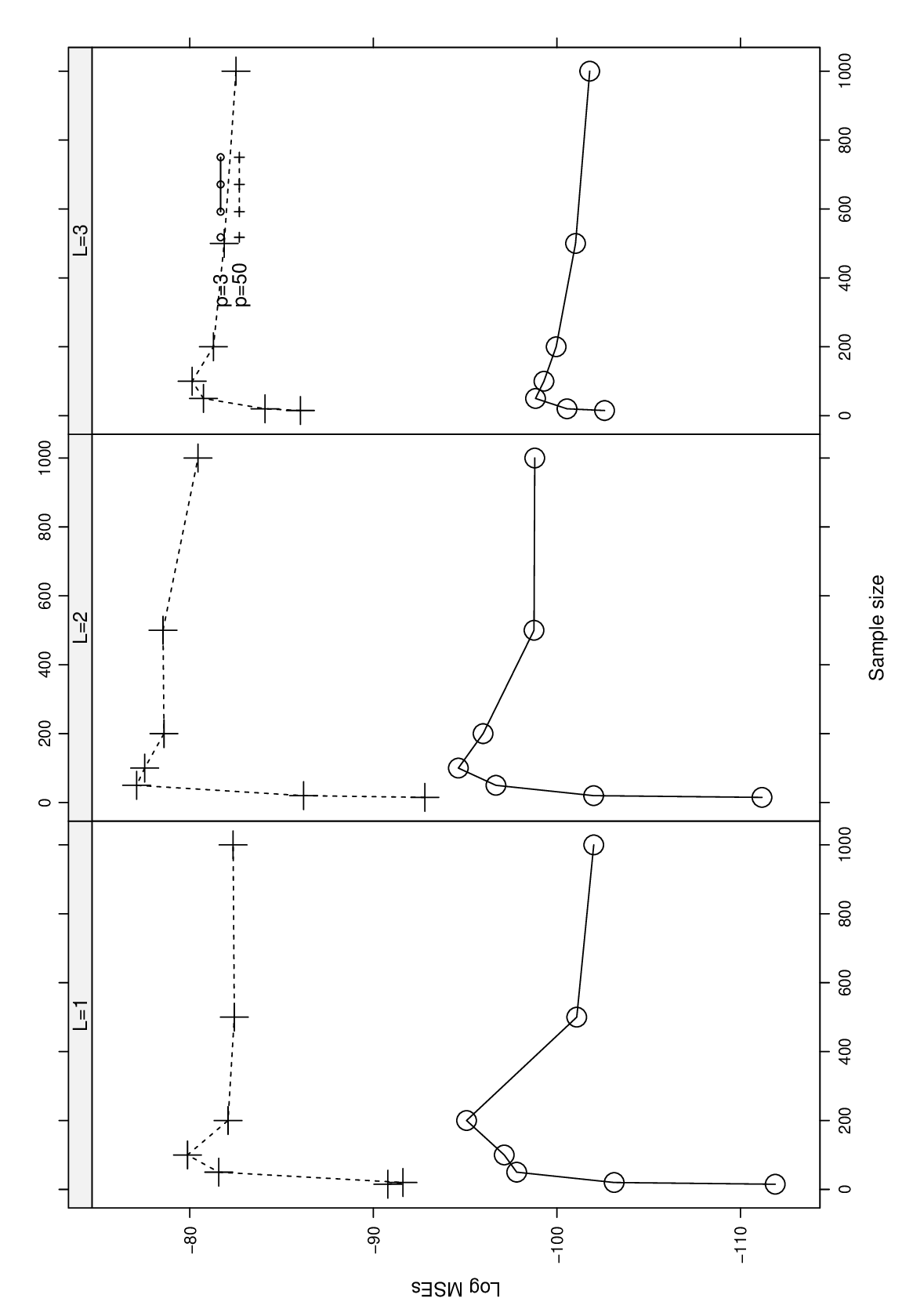}      
\end{center} 
\caption{Mean squared errors for the Hessian of $\M_3$ evaluated at $\bo{0}$ when $d=10$.}         
 \label{fig:prod10}           
\end{figure}

\begin{figure}[!hbp]  
\begin{center}
\includegraphics[height=15cm,width=9cm,angle=270]{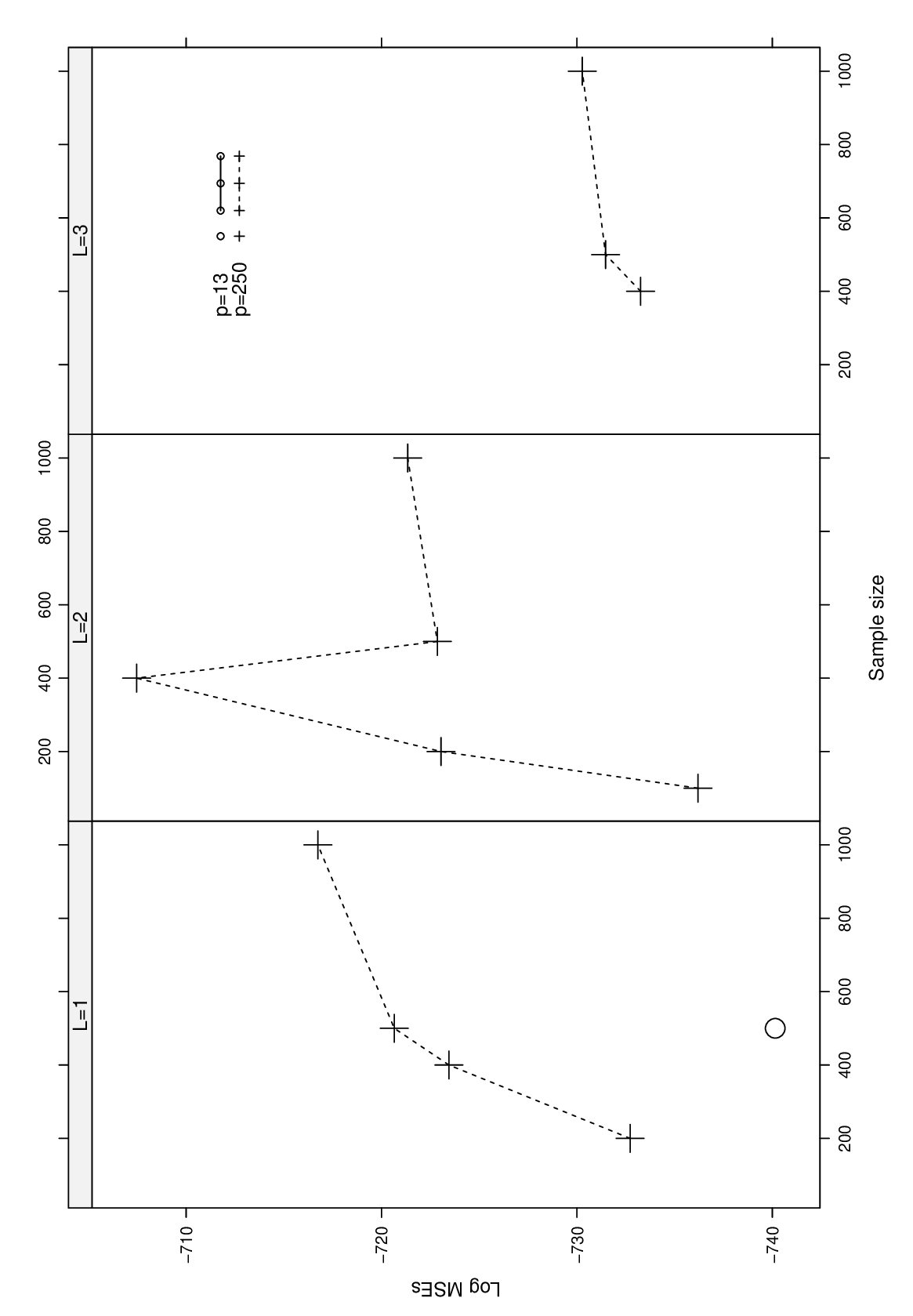}      
\end{center} 
\caption{Mean squared errors for the Hessian of $\M_3$ evaluated at $\bo{0}$ when $d=50$. The missing points correspond to almost zero values of MSEs.}         
 \label{fig:prod50}           
\end{figure}

Figures \ref{fig:expo10}-\ref{fig:expo50}  depict the MSEs against the sample size for the functions $\M_1$ when $d=10$ and $d=50$. \\
Figures \ref{fig:norm10}-\ref{fig:norm50}  depict the MSEs against the sample size for the functions $\M_2$ when $d=10$ and $d=50$.   \\ 
Figures \ref{fig:prod10}-\ref{fig:prod50}  depict the MSEs against the sample size for the functions $\M_2$ when $d=10$ and $d=50$.  \\  
Overall, MSEs decrease with $N$ and with the subscript (i.e., 1, 2, 3) of the functions considered.  
 The kernel-based estimators perform less than the estimators associated with $L=3$, as expected. Also, it appears that the $L=1$-based estimators perform well compared to those of $L=2$. Since the used kernel of order $0$ and $1$ are equal to $0.5$, more investigations using different kernels are necessary to come up with a clear numerical conclusion.

\section{Conclusion} \label{sec:con}  
Dimension-free MSEs and parametric convergence rates for constructed estimators of cross-partial derivatives and Hessian matrices have been provided, by making use of $L$ randomized  points, kernels of derivative orders, and $\ell_p$-spherical distributions. The aforementioned nice properties of the proposed estimators hold despite $L$ is independent of $|u|$, leading to lower-point-based surrogates and estimators of higher-order cross-partial derivatives. Also, such properties hold for any value of $p \geq 1$,  provided that $|u|$ is not too close to the dimensionality $d$. The recommended values of $p$ are: $p = r_0 d$ with $r_0 \in ]0,\, 0.5]$ or $p \geq 5d $ for cross-partial derivatives. For the Hessian matrix, one should use $p \geq \min(d+10, 5d)$ or $\log(d) < p \ll d$. When $L=|u|+1$, the estimators proposed in this paper coincide with those provided in \cite{lamboni26stats}, but with improved upper-bounds of MSEs. \\        

Numerical simulations show a reasonable accuracy of the kernel-based estimators for some functions.  Since the used kernel of order $0$ and $1$ are identical, more investigations using different kernels are necessary to come up with a clear numerical conclusion. 
Thus, the sample size $N$ such that  $1\leq N\leq d$ can used for the estimations. Such interesting theoretical results will be combined with a quasi-perfect orthogonal sample of $\bo{V}$ and $S$ to expect more efficient numerical results. Consequently, numerical investigations on ways of generating  quasi-perfect orthogonal samples of sizes $1\leq N\leq d$ are needed in the next future.  Moreover, since the above results are obtained under the assumption of noiseless observations, there is a need to investigative the case of noisy data in the next future. 
    
\noindent    	            
\textbf{Funding: This research received no external funding.} \\
\textbf{No AI is used in this paper.}                              
 \section*{Acknowledgments} 
 We would like to thank the two reviewers for their comments that have helped improving our manuscript. 
\begin{appendices}       
\section{Proof of Theorem \ref{theo:approxful}} \label{app:theo:approxful}
Firstly, for any $\Vec{\boldsymbol{\imath}} :=(i_1, \ldots, i_d)  \in \N^d$, denote $||\Vec{\boldsymbol{\imath}}||_1 = i_1 +\ldots+ i_{d}$ and $\Vec{\boldsymbol{u}} := \left(\indic_{u}(1), \ldots, \indic_{u}(d) \right)$. The  Taylor-type expansions of $\M\left(\bo{x} + \beta_\ell S \hh\bo{V} \right)$ about $\bo{x}$ of order $\alpha \geq |u| +1$ is given by (\cite{taylor1717,lamboni26math})   
\begin{eqnarray}     
\displaystyle      
\M\left(\bo{x} + \beta_\ell S \hh\bo{V} \right)  &=&   \sum_{p=0}^{\alpha}  \sum_{||\Vec{\boldsymbol{\imath}}||_1= p}  \frac{\mathcal{D}^{(\Vec{\boldsymbol{\imath}})}\M(\bo{x}) }{\Vec{\boldsymbol{\imath}}!} (\beta_\ell S \hh)^p  \bo{V}^{\Vec{\boldsymbol{\imath}}}  \, . \nonumber                    
\end{eqnarray}          
Multiplying such an expansion by $K_{|u|}(S)$ and taking the expectation w.r.t. $S$ yield 
\begin{eqnarray}  
\displaystyle      
 \esp_S\left[\M\left(\bo{x} + \beta_\ell S \hh\bo{V} \right)K_{|u|}(S) \right] 
&=&   \sum_{p=0}^{\alpha}  \sum_{||\Vec{\boldsymbol{\imath}}||_1= p}  \frac{\mathcal{D}^{(\Vec{\boldsymbol{\imath}})}\M(\bo{x}) }{\Vec{\boldsymbol{\imath}}!} (\beta_\ell \hh)^p  \bo{V}^{\Vec{\boldsymbol{\imath}}} \, \Upsilon_{p,|u|}  \nonumber  \\
&=& \M\left(\bo{x} \right)/2 +   \sum_{p \geq |u|}^{\alpha}  \sum_{||\Vec{\boldsymbol{\imath}}||_1= p}  \frac{\mathcal{D}^{(\Vec{\boldsymbol{\imath}})}\M(\bo{x}) }{\Vec{\boldsymbol{\imath}}!} (\beta_\ell \hh)^p  \bo{V}^{\Vec{\boldsymbol{\imath}}} \, \Upsilon_{p, |u|} \, . \nonumber  
\end{eqnarray}           
By multiplying such an expansion by the constant $C_{\ell}^{(|u|)}$, and  taking the sum over  $\ell=1, \ldots, L$, the expectation  $E_1 := \sum_{\ell=1}^L C_{\ell}^{(|u|)} \esp_{SV}\left[\M\left(\bo{x} + \beta_\ell S \hh\bo{V} \right) K_{|u|}(S) \prod_{k \in u} V_k \right]$ becomes 
\begin{eqnarray}         
\displaystyle     
E_1  &=&  \mathcal{D}^{|u|}\M(\bo{x})  \hh^{|u|} \esp\left[\prod_{k \in u} V_k^2\right]
\Upsilon_{|u|}  \sum_{\ell=1}^L C_{\ell}^{(|u|)} \beta_\ell^{|u|} \nonumber  \\
& &  +  \sum_{p \geq |u|+1}^{\alpha}  \sum_{||\Vec{\boldsymbol{\imath}}||_1= p}  \frac{\mathcal{D}^{(\Vec{\boldsymbol{\imath}})}\M(\bo{x}) }{\Vec{\boldsymbol{\imath}}!}  \hh^p 
\esp\left[ \bo{V}^{\Vec{\boldsymbol{\imath}}} \prod_{k \in u} V_k \right]
 \, \Upsilon_{p,|u|} \sum_{\ell=1}^L C_{\ell}^{(|u|)} \beta_\ell^{p} \, . \nonumber 
\end{eqnarray}         
The quantity    
$$
\displaystyle      
\esp\left[ \bo{V}^{\Vec{\boldsymbol{\imath}}} \prod_{k \in u} V_k \right] =
  \esp \left[ \bo{V}^{\Vec{\boldsymbol{\imath}} + \Vec{\boldsymbol{u}}}	\right] \neq 0 \, ,  \nonumber   
$$ 
if and only if  
$ \Vec{\boldsymbol{\imath}} + \Vec{\boldsymbol{u}} = 2\Vec{\bo{q}},\;  \forall \, \Vec{\bo{q}} \in \N^d$. 
Equation $\Vec{\boldsymbol{\imath}} + \Vec{\boldsymbol{u}} = 2\Vec{\bo{q}}$ implies  
$i_k =2q_k \geq 0$ if $k\notin u$ and $i_k=2q_k-1\geq 0$ otherwise. Thus, using $i_k =2q_k +1$ when $k \in u$ is much convenient, and it leads to $\Vec{\boldsymbol{\imath}} = 2\Vec{\bo{q}} + \Vec{\boldsymbol{u}}$, $\forall \, \Vec{\bo{q}} \in \N^d $, which also implies that $||  \Vec{\boldsymbol{\imath}}||_1 \geq ||\Vec{\boldsymbol{u}}||_1$.  We then obtain $\mathcal{D}^{|u|}\M$ when $||\Vec{\bo{q}}||_1 =0$ or $\Vec{\boldsymbol{\imath}} = \Vec{\boldsymbol{u}}$. Consequently, using the fact that  
$
\Upsilon_{|u|}  \sum_{\ell=1}^L C_{\ell}^{(|u|)} \beta_\ell^{|u|} =1
$ 
and  making the change of the variables of the forms $r=p-||\Vec{\boldsymbol{u}}||_1$ and  $\Vec{\boldsymbol{\imath}} = 2\Vec{\bo{q}} + \Vec{\boldsymbol{u}}$ 
lead to write   
\begin{eqnarray}      
\displaystyle     
\frac{E_1}{\hh^{|u|} \sigma_{|u|}^2}  &=&  \mathcal{D}^{|u|}\M(\bo{x})  +  \sum_{r \geq 1}^{\alpha}  \sum_{||\Vec{\boldsymbol{q}}||_1= r}  \frac{\mathcal{D}^{(2\Vec{\bo{q}} + \Vec{\boldsymbol{u}})}\M(\bo{x}) }{(2\Vec{\bo{q}} + \Vec{\boldsymbol{u}} )!}  \hh^{2r}  
\frac{\esp\left[ \bo{V}^{2\Vec{\bo{q}} + 2\Vec{\boldsymbol{u}}} \right]}{\sigma_{|u|}^2}
 \Upsilon_{2r + |u|, |u|} \sum_{\ell=1}^L C_{\ell}^{(|u|)} \beta_\ell^{2r + |u|} 
 \nonumber  \, ,   
\end{eqnarray}         
and  
$$
\displaystyle  
\mathcal{D}^{|u|}\M(\bo{x}) = \frac{1}{\hh^{|u|} \sigma_{|u|}^2} \sum_{\ell=1}^L C_{\ell}^{(|u|)} \esp_{SV}\left[\M\left(\bo{x} + \beta_\ell S \hh\bo{V} \right) K_{|u|}(S) \prod_{k \in u} V_k \right] + \mathcal{O}(\hh^2) \, .   
$$  
The one point-based surrogate holds by taking $\beta_1=1$ and $ C_{1}^{(|u|)} =\frac{1}{\Upsilon_{|u|}}$, and the fact that $\esp\left[ \esp[\M\left(\bo{x} + \beta_\ell S \hh\bo{V} \right) K_{|u|}(S)]\bo{V}^{\Vec{\boldsymbol{u}}} \right]=0$ because  $\esp\left[\bo{V}^{\Vec{\boldsymbol{u}}} \right]=0$. 

\section{Proof of Theorem \ref{theo:mseall}} \label{app:theo:mseall}
Since $\M \in \mathcal{H}_{|u|+1}$, it follows that  
$$
\displaystyle   
\left| \M(\bo{x}+ \beta_\ell  \hh\bo{V}) -  \sum_{||\Vec{\boldsymbol{\imath}}||_1=0}^{|u|-1} 
\mathcal{D}^{(\Vec{\boldsymbol{\imath}})}\M(\bo{x}) (\hh\beta_\ell)^{||\Vec{\boldsymbol{\imath}}||_1}  \frac{\bo{V}^{\Vec{\boldsymbol{\imath}}}}{\Vec{\boldsymbol{\imath}} !} \right| \leq M_{|u|} \left|\beta_\ell  \hh \right|^{|u|} \norme{\bo{V}}^{|u|} \, .
$$      
Firstly, keeping in mind Equations (\ref{eq:funeq}), consider the function   
$$ 
\displaystyle   
g\left( \bo{V}\right) := \sum_{\ell=1}^{L} C_\ell^{(|u|)} \mathsf{F} \left(\bo{x} + \beta_\ell \hh\bo{V} \right)=  \sum_{\ell=1}^{L} C_\ell^{(|u|)} \esp_S\left[\M\left(\bo{x} + \beta_\ell S \hh\bo{V} \right)K_{|u|}(S) \right]  \, .  
$$
The identity $\sum_{\ell=1}^{L} C_\ell^{(|u|)} =0$ (see (\ref{eq:const}))  leads to  $g\left( \bo{0}\right) = \sum_{\ell=1}^{L} C_\ell^{(|u|)} \mathsf{F}(\bo{x}) = 0$ and $g\left( \bo{V}\right)=g\left( \bo{V}\right) - g\left( \bo{0}\right)$. 

 Using Equation (\ref{eq:exptaleq}), one can then write      
\begin{eqnarray}  \label{eq:GV}
\displaystyle      
\left| g\left( \bo{V}\right) \right| &=& \left| \sum_{\ell=1}^{L} C_\ell^{(|u|)} \left[ \mathsf{F}(\bo{x} + \beta_\ell \hh\bo{V}) -  \sum_{||\Vec{\boldsymbol{\imath}}||_1=0}^{|u|-1} 
\mathcal{D}^{(\Vec{\boldsymbol{\imath}})}\M(\bo{x}) (\hh \beta_\ell)^{||\Vec{\boldsymbol{\imath}}||_1}  \frac{\bo{V}^{\Vec{\boldsymbol{\imath}}}}{\Vec{\boldsymbol{\imath}} !} \Upsilon_{||\Vec{\boldsymbol{\imath}}||_1, |u|}\right]    \right|   \nonumber \\ 
& \leq &  \sum_{\ell=1}^{L} \left| C_\ell^{(|u|)}\right| \esp_{S}  \left| \M(\bo{x}+ \beta_\ell S \hh \bo{V})K_{|u|}(S) -  \sum_{||\Vec{\boldsymbol{\imath}}||_1=0}^{|u|-1} \mathcal{D}^{(\Vec{\boldsymbol{\imath}})}\M(\bo{x}) (\hh S\beta_\ell)^{||\Vec{\boldsymbol{\imath}}||_1}  \frac{\bo{V}^{\Vec{\boldsymbol{\imath}}}}{\Vec{\boldsymbol{\imath}} !} K_{|u|}(S)\right| \nonumber \\   
& \leq &  M_{|u|} \norme{\bo{V}}^{|u|}  \hh^{|u|} \esp_{S}\left[\left| K_{|u|}(S) S^{|u|} \right| \right]  \sum_{\ell=1}^{L} \left| C_\ell^{(|u|)} \beta_\ell^{|u|} \right| \, ,            
\end{eqnarray}      
by independence between $S$ and $\bo{V}$. When $L=1$, taking $g_1\left(\bo{V}\right) :=\mathsf{F} \left(\bo{x} +  \hh\bo{V} \right)- \esp\left[\mathsf{F} \left(\bo{x} +  \hh\bo{V} \right) \right]$ is sufficient to obtain the same upper-bound for $|g_1\left(\bo{V}\right)-g_1\left(\bo{0}\right)|$.\\   
   
Secondly, defining $G\left( \bo{V}\right)  := \left| g\left(\bo{V}\right) \right|^{1/|u|}$ leads to     
$$
G\left( \bo{V}\right) \leq \left( M_{|u|}  \hh^{|u|} \bar{\Upsilon}_{|u|}  \digamma_{|u|}  \right)^{1/|u|}  \norme{\bo{V}} =: L_G  \norme{\bo{V}}\, ,                 
$$     
meaning that $G\left( \bo{V}\right)$ is a  Lipschitz function w.r.t. $ \bo{V}$, as $G\left( \bo{0}\right)=0$. The Lipschitz constant at the point $\bo{0}$ is given by $L_G :=\left( M_{|u|}  \hh^{|u|} \bar{\Upsilon}_{|u|}  \digamma_{|u|}  \right)^{1/|u|}$, and it is sufficient for the concentration inequality. Since $\bo{V} =R \bo{U}$, the exponential concentration inequality associated with $\bo{U}$  (see \cite{ledoux01}) implies that of  $G\left(R\bo{U}\right)$ (see \cite{louart20}), and it follows from \cite{lamboni26axioms} (Lemma 2) that 
\begin{eqnarray}  \label{eq:concGV}     
\displaystyle   
 \esp\left[\left|g\left(\bo{V} \right)- g\left(\bo{0} \right)\right|^4\right]
&=& \esp\left[\left|g\left(\bo{V} \right)\right|^4\right]  
 = \esp\left[\left| G\left(\bo{V} \right)\right|^{4|u|}\right]  
= \esp\left[\left|G\left(\bo{V} \right) - G\left(\bo{0} \right) \right|^{4|u|}\right] \nonumber \\
& \leq  &   
\frac{4|u| C  \Gamma(4|u|/p)}{p c_0^{4|u|/p}} \frac{L_0^{4}}{d^{^{4|u|/p}}} \esp\left[R^{4|u|} \right]  \, ,                
\end{eqnarray}  
with $C, c_0$ being constants depending only on $p$, and $L_0^4 := L_G^{4|u|} = \left( M_{|u|}  \hh^{|u|} \bar{\Upsilon}_{|u|}  \digamma_{|u|}  \right)^{4}$. \\  
          
Thirdly, the variance of the proposed estimator, that is, $V_{var} := \var \left[\widehat{\mathcal{D}^{|u|}_N\M}(\bo{x}) \right]$ is given by        
\begin{eqnarray}  
\displaystyle  
V_{var} & := & 
\frac{1}{N \sigma_u^{4} \hh^{2|u|}} \var \left[  \left\{ \sum_{\ell=1}^{L} C_\ell^{(|u|)} \mathsf{F}(\bo{x}+ \beta_\ell  \boldsymbol{\hh}\bo{V}) \right\} \prod_{k \in u} V_{k} \right] \nonumber \\  
& = &
\frac{1}{N \sigma_u^{4} \hh^{2|u|}} \var \left[  \left\{ g\left( \bo{V}\right) - g\left( \bo{0}\right) \right\} \prod_{k \in u} V_{k} \right] \leq \frac{1}{N \sigma_u^{4} \hh^{2|u|}} \esp \left[  \left\{ g\left( \bo{V}\right) - g\left( \bo{0}\right) \right\}^2 \prod_{k \in u} V_{k}^2 \right] \nonumber \\  
&\leq & \frac{1}{N \sigma_u^{4} \hh^{2|u|}} \sqrt{\esp \left[  \left\{ g\left( \bo{V}\right) - g\left( \bo{0}\right) \right\}^4 \right]} \sqrt{\esp \left[ \prod_{k \in u} V_{k}^4 \right]} \nonumber  
\end{eqnarray}      
Fourthly, $\bo{V} = R\bo{U}$ implies $\esp \left[ \prod_{k \in u} V_{k}^4 \right] =\esp \left[ \prod_{k \in u} U_{k}^4 \right] \esp \left[ R^{4|u|} \right]$ and 
 $$
\displaystyle  
\sqrt{ \esp \left[ \prod_{k \in u} V_{k}^4 \right]} \leq \sqrt{\esp \left[ R^{4|u|} \right]} \sqrt{\esp\left[ U_1^{4|u|} \right]} =  \sqrt{\esp \left[ R^{4|u|} \right]} \left\{ \frac{\Gamma((4|u| +1)/p) \Gamma(d/p)}{\Gamma(1/p) \Gamma(d/p+ 4|u|/p) }  \right\}^{1/2}  \, ,      
$$       
thanks to Lemma 4.6 form \cite{valle12}. \\ 
Finally, combining all these elements with Equation (\ref{eq:sigur}) yields 
\begin{eqnarray}    
\displaystyle  
V_{var} &\leq & \frac{1}{N \sigma_u^{4} \hh^{2|u|}} \sqrt{\frac{4|u| C  \Gamma(4|u|/p)}{p c_0^{4|u|/p}} \frac{L_0^{4}}{d^{^{4|u|/p}}}} \esp\left[R^{4|u|} \right] \left\{ \frac{\Gamma((4|u| +1)/p) \Gamma(d/p)}{\Gamma(1/p) \Gamma(d/p+ 4|u|/p) }  \right\}^{1/2}   \nonumber  \\  
 &\leq & \frac{M_{|u|}^2 \digamma_{|u|}^2 \bar{\Upsilon}_{|u|}^2}{N d^{^{2|u|/p}}} \sqrt{\frac{4|u| C  \Gamma(4|u|/p)}{p c_0^{4|u|/p}}} \esp\left[\frac{R^{4|u|}}{\sigma_u^{4}} \right] \left\{ \frac{\Gamma((4|u| +1)/p) \Gamma(d/p)}{\Gamma(1/p) \Gamma(d/p+ 4|u|/p) }  \right\}^{1/2}   \nonumber  \\  
& \stackrel{(\ref{eq:sigur})}{\leq} & \frac{M_{|u|}^2 \digamma_{|u|}^2 \bar{\Upsilon}_{|u|}^2}{N d^{^{2|u|/p}}} A_{3} \left\{ \frac{\Gamma(d/p)}{\Gamma(d/p+ 4|u|/p) }  \right\}^{1/2}        
\frac{\esp\left[R^{4|u|} \right]}{\esp^2\left[R^{2|u|}\right]} \frac{\Gamma^2\left( (d+ 2|u|)/p \right)}{\Gamma^2\left( d/p\right)} \left[\frac{\Gamma\left( 1/p\right)}{\Gamma\left(3/p \right)} \right]^{2|u|}    \nonumber \\  
& =& 
 \frac{M_{|u|}^2 \digamma_{|u|}^2 \bar{\Upsilon}_{|u|}^2}{N d^{^{2|u|/p}}} A_{4}  \frac{\Gamma^2\left( (d+ 2|u|)/p \right)}{\Gamma^{1/2}(d/p+ 4|u|/p) \Gamma^{3/2}\left( d/p\right)}       
\frac{\esp\left[R^{4|u|} \right]}{\esp^2\left[R^{2|u|}\right]}     \nonumber   
 \, ,  
\end{eqnarray}       
with       
$$
\displaystyle  
A_{3} :=  \sqrt{\frac{4|u| C  \Gamma(4|u|/p)}{p c_0^{4|u|/p}}} 
  \left\{ \frac{\Gamma((4|u| +1)/p)}{\Gamma(1/p)} \right\}^{1/2} \, , 
$$    
and   
$$
\displaystyle   
A_{4} := \sqrt{\frac{4|u| C  \Gamma(4|u|/p)}{p c_0^{4|u|/p}}}   \left\{ \frac{\Gamma((4|u| +1)/p)}{\Gamma(1/p)} \right\}^{1/2}
 \left[\frac{\Gamma\left( 1/p\right)}{\Gamma\left(3/p \right)} \right]^{2|u|} \, .        
$$   

\section{Proof of Theorem \ref{theo:msehessall}} \label{app:theo:msehessall}
\subsection{Bias analysis} 
Let us start with the squared bias, that is, $ \normf{ H(\bo{x}) -\esp\left[ \widehat{H}_{N, L}(\bo{x}) \right]}^2$. Based on Corollary \ref{coro:parderordks} and using $|u|=2$, the squared bias of the off-diagonal components of $\widehat{H}_{N, L}(\bo{x})$ is bounded by     
$$  
\displaystyle   
(d^2-d)\hh^2 d  M_{3}^2  \bar{\digamma}_{3, 2}^2 C_{p}^2 K_{1,p,d, 2}^2  \frac{\esp^2 \left[R^{5} \right]}{\esp^2 \left[R^{4} \right]} \, . 
$$
 The squared bias of the diagonal components is obtained by applying Theorem 3 from \cite{lamboni26stats}, keeping in mind the presence of $\Upsilon_{p, 3}$ (see Equation (\ref{eq:exptaleq})). It is bounded by 
$$
\displaystyle  
d \hh^2   M_{3}^2  \bar{\digamma}_{3, 2}^2 \frac{\esp^2 \left[R^{5} \right]}{\esp^2 \left[R^{4} \right]}
 4 K_{5,d,p}^2 ||\mathcal{A}_1^{-1} ||_s^2 \, ,     
$$   
and the upper-bound of the bias holds.  
\subsection{Variance analysis} 
Concerning the variance of the estimator, one can check that   
\begin{eqnarray}       
\displaystyle   
\var_{\vect} &:=& 
\esp \left[\normf{\widehat{H}_{N, L}(\bo{x}) - \esp\left[\widehat{H}_{N, L}(\bo{x}) \right]}^2 \right] \nonumber \\
&=& \esp \left[\norme{\vect\left( \widehat{H}_{N, L}(\bo{x}) \right) - \esp\left[\vect\left( \widehat{H}_{N, L}(\bo{x}) \right) \right]}^2 \right]  \, , \nonumber 
\end{eqnarray} 
with $\vect$ being the vectorization operator. Using the representation $\bo{V} =R \bo{U}$ and the fact that $\mathcal{E}_1 =\sigma_2^2 \mathcal{A}_1$ yields
$
\widehat{H}_{N, L}(\bo{x}) := \frac{1}{N \hh^2} \sum_{i=1}^N  \sum_{\ell=1}^L C_{\ell}^{(2)} \mathsf{F}\left(\bo{x} + \beta_\ell \hh\bo{V}_i \right)   \mathcal{M}_i  
$    
with       
$$ 
\displaystyle   
 (\mathcal{M}_1)_{k_1 k_2} = \frac{R^2_1}{\sigma_2^2}
\left\{ \begin{array}{cc}
  2\sum_{r=1}^d \left(\mathcal{A}_1^{-1} \right) _{k_1 r} U_{1, r}^2 & \mbox{if} \, k_1 =k_2 \\
	U_{1,k_1} U_{1,k_2}  & \mbox{otherwise} \\       
	\end{array}    
\right.  =: \frac{R^2_1 \mathcal{G}}{\sigma_2^2}
 \, .    
$$    
Now, define 
$$
\displaystyle  
g(\bo{V}) := \left\{
\begin{array}{cc}
 \sum_{\ell=1}^{L}  C_{\ell}^{(2)} \mathsf{F}\left(\bo{x}+ \beta_\ell  \hh \bo{V} \right) & \mbox{if} \;  L=2 \\
  C_{1}^{(2)} \left\{ \mathsf{F}\left(\bo{x}+  \hh \bo{V} \right) -\esp\left[\mathsf{F}\left(\bo{x}+   \hh \bo{V} \right) \right] \right\} & \mbox{if} \, L=1 \\ 
\end{array}
\right. \, ,        
$$
leading to $g(\bo{V}) =g(\bo{V})  -g(\bo{0})$. Keeping in mind Equation (\ref{eq:concGV}), that is, 
$$
\displaystyle   
 \esp\left[\left|g\left(\bo{V} \right)- g\left(\bo{0} \right)\right|^4\right]
\leq    
\frac{8 C  \Gamma(8/p)}{p c_0^{8/p}} \frac{\left( M_{2}  \hh^{2} \bar{\Upsilon}_{2}  \digamma_{2}  \right)^{4}}{d^{^{8/p}}} \esp\left[R^{8} \right]  \, ,                
$$  
with $C, c_0$ being constants depending only on $p$ and $|u|=2$.,  one can write     
\begin{eqnarray}        
\displaystyle    
\var_{\vect} & \leq & \frac{1}{N \hh^4}  \esp \left[\norme{ \vect( \mathcal{M}_1 )
 \sum_{\ell=1}^L C_{\ell}^{(2)}  \M\left(\bo{x} + \beta_\ell \hh\bo{V}_1 \right)}^2 \right] \nonumber \\
& \leq & \frac{1}{N \hh^4}  \esp \left[\norme{ \vect( \mathcal{M}_1 ) g(\bo{V}_1)}^2 \right] 
= \frac{1}{N \hh^4}  \esp \left[\norme{ \vect( \mathcal{M}_1)}^2  g^2(\bo{V}_1)\right] 
  \nonumber \\          
& \leq & \frac{1}{N \hh^4} \sqrt{  
\esp \left[\left\{  g(\bo{V}_1) - g(\bo{0}) \right\}^4\right]} \sqrt{\esp \left[\norme{\vect( \mathcal{M}_1) }^4\right]}       \nonumber   \\ 
& \leq & \frac{M_{2}^2 \bar{\Upsilon}_{2}^2  \digamma_{2}^2}{N d^{^{4/p}}} 
\sqrt{\frac{8 C  \Gamma(8/p)}{p c_0^{8/p}} } \sqrt{\esp\left[R^{8} \right]}
\sqrt{\frac{\esp\left[R^8 \right]}{(\sigma_2^2)^4}\, \esp \left[\norme{\vect( \mathcal{G}) }^4\right]} 
  \nonumber \\
& \leq & \frac{M_{2}^2 \bar{\Upsilon}_{2}^2  \digamma_{2}^2}{N d^{^{4/p}}} 
\sqrt{\frac{8 C  \Gamma(8/p)}{p c_0^{8/p}} } 
\frac{\esp\left[R^8 \right]}{(\sigma_2^2)^2} 
\sqrt{\esp \left[\norme{\vect( \mathcal{G}) }^4\right]}  \nonumber \, .
\end{eqnarray}     

For the quantity $\esp \left[\norme{\vect( \mathcal{G}) }^4\right]$ wuth
$$  
\displaystyle  
 \mathcal{G}_{k_1 k_2} = 
\left\{ \begin{array}{cc} 
  2\sum_{r=1}^d \left(\mathcal{A}_1^{-1} \right) _{k_1 r} U_{r}^2 & \mbox{if} \; k_1 =k_2 \\
	U_{k_1} U_{k_2}  & \mbox{otherwise} \\          
	\end{array}    
\right. \, ,      
$$   
consider first the  off-diagonal entry $\mathcal{G}_{k_1 k_2}$ with $k_1 \neq k_2$, and note that
$$ 
\displaystyle 
\norme{\nabla \mathcal{G}_{k_1 k_2}}^2 = U_{k_1}^2 + U_{k_2}^2 \leq 2 \, .
$$
As a matter of fact, the off-diagonal entries of $\mathcal{G}$ are $2$- Lipschitz functions  w.r.t. $\bo{U}$, and $\mathcal{G}_{k_1, k_2}$ is a  $p$-exponentially concentrated random variable with the parameter $2 d^{-1/p}$. \\
 Now consider a new matrix $\tilde{\mathcal{G}}$ such that $\tilde{\mathcal{G}}_{k_1,k_2} :=\mathcal{G}_{k_1, k_2}$ if $k_1 \neq k_2$, and $\tilde{\mathcal{G}}_{k,k} := U_k U_{k+1}$ with $U_{d+1} =U_1$. Note that $\tilde{\mathcal{G}}$ is a symmetric matrix, and 
$$
\displaystyle 
\sum_{1\leq k_1 <k_2\leq d} U_{k_1}^2 U_{k_2}^2 \leq \normf{\tilde{\mathcal{G}}}^2 \, .
$$
According to Proposition 8.20 and Corollary 8.21 in \cite{ledoux01}, the ordered list of the eigenvalues of $\tilde{\mathcal{G}}$ (i.e., $\Lambda :=(\lambda_1, \ldots, \lambda_d)$) is also a $p$-exponentially concentrated random vector with the parameter $2 d^{-1/p}$.  Therefore, $\norme{\Lambda}$ is a $p$-exponentially concentrated random variable with the parameter $2 d^{-1/p} d^{1/p} = 2$ (see Proposition 2.11 in \cite{louart20}). Finally, as $x \mapsto x^4$ is $\tau_4$- Lipschitz function, then $\norme{\Lambda}^4$ is a $p$-exponentially concentrated random variable with the parameter $2 \tau_4$, and one can write  
$$    
\displaystyle  
\esp\left[\left(\sum_{k_1 <k_2} U_{k_1}^2 U_{k_2}^2 \right)^2\right]  
\leq \esp\left[\normf{\tilde{\mathcal{G}}}^4 \right] =  
\esp\left[\trace^2\left( \tilde{\mathcal{G}} \tilde{\mathcal{G}}\right)\right]
= \esp\left[\trace^2\left(\Lambda^2\right)\right]
= \esp\left[\norme{\Lambda}^4\right]     
\leq  2 \tau_4 C_g \, ,            
$$ 
with $C_g$ a constant that depends only on $p$. \\     
Secondly, one can write        
\begin{eqnarray}           
\displaystyle 
\esp \left[\norme{\vect( \mathcal{G}) }^4\right] &=& 
\esp \left[\left( 4\norme{ \mathcal{A}_1^{-1} \bo{U}^2}^2 + \sum_{1\leq k_1 <k_2\leq d} U_{k_1}^2 U_{k_2}^2 \right)^2   \right]    \nonumber \\     
& \leq &  2 \esp \left[16\norme{ \mathcal{A}_1^{-1} \bo{U}^2}^4 + \left(\sum_{1\leq k_1 <k_2\leq d} U_{k_1}^2 U_{k_2}^2 \right)^2   \right]    \nonumber \\     
& \leq & 32 \norms{\mathcal{A}_1^{-1}}^4    \esp \left[ \norme{\bo{U}^2}^4 \right] + 4 \tau_4 C_g    \, . \nonumber  
\end{eqnarray}      
Regrading $\esp \left[ \norme{\bo{U}^2}^4 \right]$,  one can check that 
$$  
\displaystyle     
\esp \left[\norme{\bo{U}^2}^4 \right] = \esp \left[\sum_{r=1}^d U_r^4 \right]^2 \leq  d \esp \left[\sum_{r=1}^d U_r^8 \right] = d^2 \esp \left[U_1^8 \right] = d^2 \frac{\Gamma(9/p) \Gamma(d/p)}{\Gamma(1/p) \Gamma((d+8)/p)} \, ,      
$$ 
keeping in mind Lemma 4.6 provided in \cite{valle12}. Also, note that 
$$  
\displaystyle     
\esp \left[\norme{\bo{U}^2}^4 \right] = \esp \left[\sum_{r=1}^d U_r^4 \right]^2  \leq 
\esp \left[\sum_{r=1}^d U_r^2 \right]^2 
= \esp \left[\norme{\bo{U}}^4 \right] \leq  4 \frac{\Gamma(4/p)}{p (c')^{4/p}} \, ,
$$   
as $|U_r|\leq 1$.       
        
Finally, by combining all these elements,  one obtains       
\begin{eqnarray}    
\displaystyle          
\var_{\vect} & \leq &  \frac{M_{2}^2 \bar{\Upsilon}_{2}^2  \digamma_{2}^2}{N d^{^{4/p}}} 
\sqrt{\frac{8 C  \Gamma(8/p)}{p c_0^{8/p}} } 
\frac{\esp\left[R^8 \right]}{(\sigma_2^2)^2} 
\sqrt{128 \norms{\mathcal{A}_1^{-1}}^4 \frac{\Gamma(4/p)}{p (c')^{4/p}} +  4 \tau_4 C_g } \nonumber \\  
&\leq &   \frac{M_{2}^2 \bar{\Upsilon}_{2}^2  \digamma_{2}^2 C_{2,p}}{N d^{^{4/p}}}  \frac{\esp\left[R^8 \right]}{\esp^2 \left[R^4 \right]} \left[\frac{ \Gamma^2(1/p)\Gamma((d+4)/p)}{\Gamma^2(3/p) \Gamma(d/p)} \right]^2   \, ,   \nonumber            
\end{eqnarray}    
with        
$$
\displaystyle    
C_{2,p} := \sqrt{128 \norms{\mathcal{A}_1^{-1}}^4 \frac{\Gamma(4/p)}{p (c')^{4/p}} +  4 \tau_4 C_g}
\, , 
$$
being a constant that does not depend on $d$.  
By taking   
$$
\displaystyle    
C_{2,p,d}' := \sqrt{32 \norms{\mathcal{A}_1^{-1}}^4 d^2 \frac{\Gamma(9/p) \Gamma(d/p)}{\Gamma(1/p) \Gamma((d+8)/p)} +  4 \tau_4 C_g} \, ,       
$$ 
one can write     
\begin{eqnarray}    
\displaystyle          
\var_{\vect} &\leq &   \frac{M_{2}^2 \bar{\Upsilon}_{2}^2  \digamma_{2}^2}{N d^{^{4/p}}}  \frac{\esp\left[R^8 \right]}{\esp^2 \left[R^4 \right]} \left[\frac{ \Gamma^2(1/p)\Gamma((d+4)/p)}{\Gamma^2(3/p) \Gamma(d/p)} \right]^2 \min \left(C_{2,p}, \, C_{2,p,d}' \right)   \, .  \nonumber 
\end{eqnarray}           

\section{Additional figures  for the bandwidth selection} \label{app:simuk}
Selected figures of  MSEs for $\M_1$ for different values of $\hh=(1/N)^{1/k}$ with $k=1, 2, 4, 8, 18, 32$
 \begin{figure}[!hbp]   
\begin{center}
\includegraphics[height=15cm,width=9cm,angle=270]{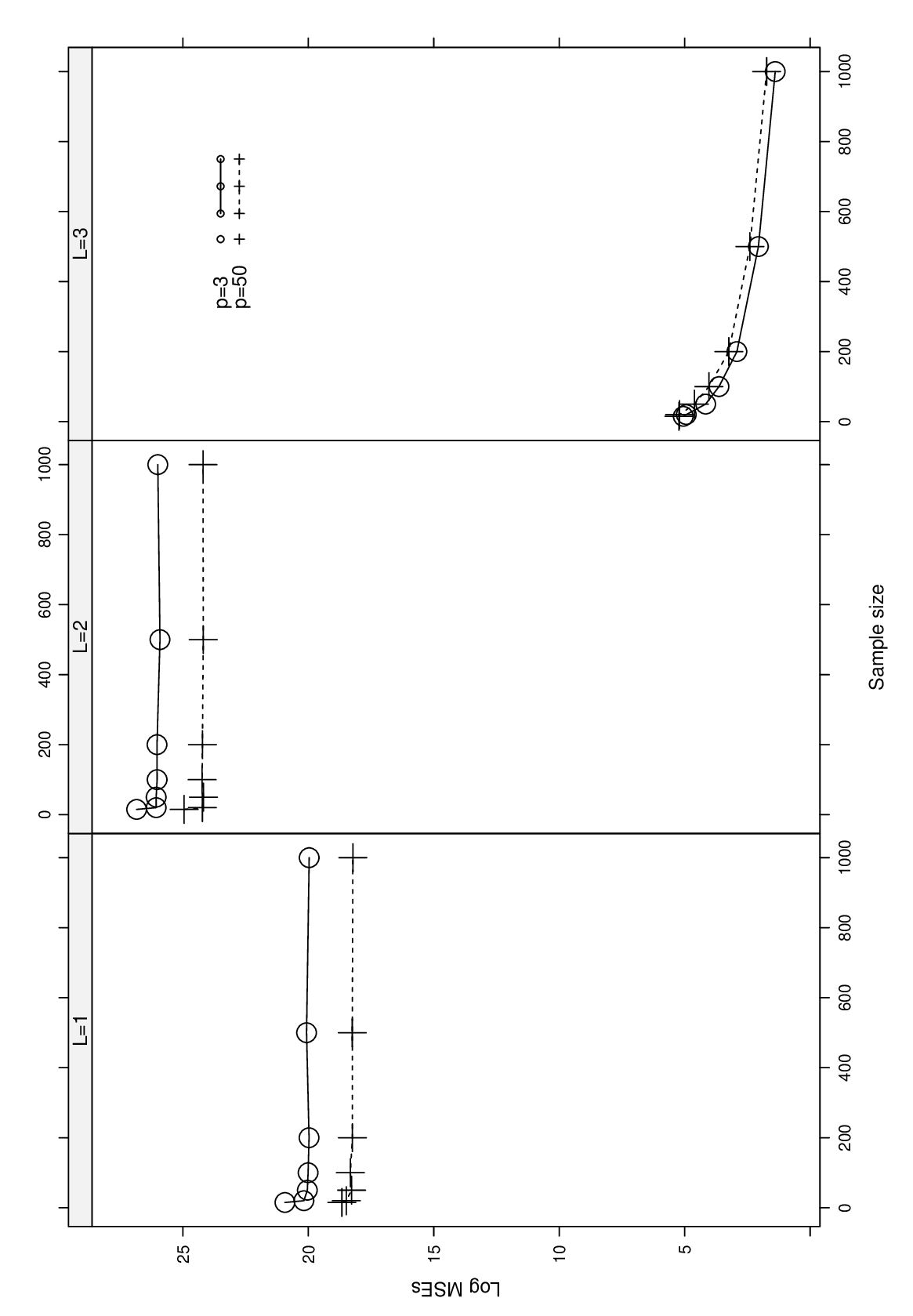}      
\end{center} 
\caption{Mean squared errors for the Hessian of $\M_1$ evaluated at $\bo{0}$ when $d=10$ and $\hh=(1/N)^{1/2}$.}         
 \label{fig:expo1012}           
\end{figure}          
 \begin{figure}[!hbp]  
\begin{center}
\includegraphics[height=15cm,width=9cm,angle=270]{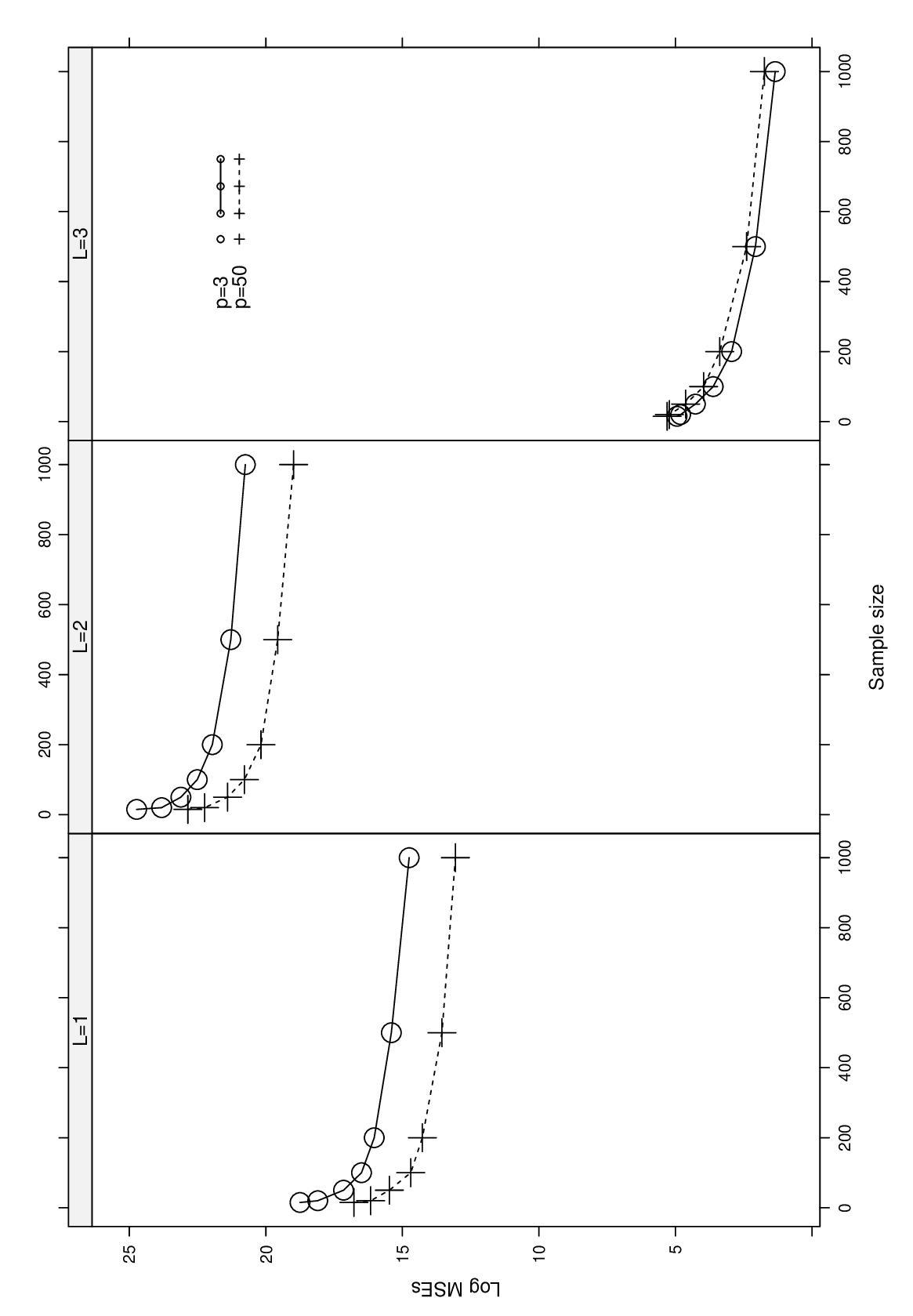}      
\end{center} 
\caption{Mean squared errors for the Hessian of $\M_1$ evaluated at $\bo{0}$ when $d=10$ and $\hh=(1/N)^{1/8}$.}         
 \label{fig:expo1018}           
\end{figure}          
 \begin{figure}[!hbp]  
\begin{center}
\includegraphics[height=15cm,width=9cm,angle=270]{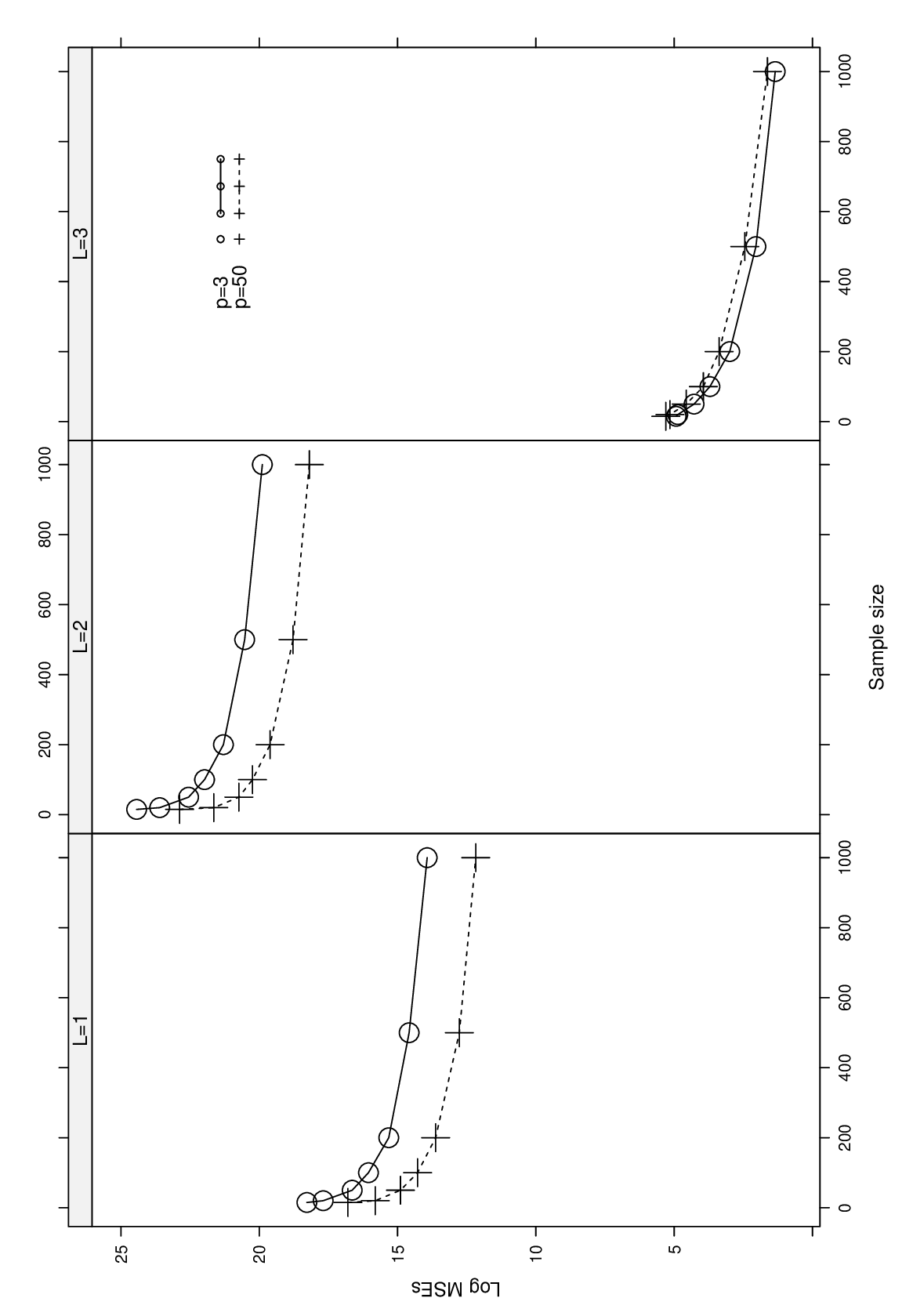}      
\end{center} 
\caption{Mean squared errors for the Hessian of $\M_1$ evaluated at $\bo{0}$ when $d=10$ and $\hh=(1/N)^{1/16}$.}         
 \label{fig:expo10116}           
\end{figure}          
It appears that MSEs decrease with $\hh=(1/N)^{1/k}$. We then use $\hh=(1/N)^{1/128}$ as the optimal  bandwidth. Such a bandwidth is used for all of the three functions.    
       
\end{appendices}                                           

\end{document}